\documentclass[a4paper,11pt]{article}

\usepackage{amsmath}
\usepackage{amssymb}
\usepackage{amsthm}
\usepackage{amsfonts}
\usepackage{mathtools}
\usepackage{bm}
\usepackage{graphicx}
\usepackage{tikz}
\usepackage{pgfplots}
\usepgfplotslibrary{groupplots}
\pgfplotsset{compat=1.17}

\usepackage[utf8]{inputenc}
\usepackage{subcaption}
\usepackage{caption}

\usepackage{titlesec}
\usepackage{enumitem}
\usepackage{mathtools}
\usepackage{listings}
\usepackage{geometry}
\usepackage{bbm}
\usepackage{xcolor}

\usepackage{mathrsfs}
\usepackage{listings}
\usepackage{booktabs}
\usepackage{multirow}
\usepackage{floatrow}
\newfloatcommand{capbtabbox}{table}[][\FBwidth]
\usepackage{blindtext}
\usepackage{colortbl}
\usepackage{placeins}
\usepackage{hyperref}
\hypersetup{
	colorlinks=true,
	linkcolor=blue,
	filecolor=blue,      
	urlcolor=blue,
	citecolor= blue
}

\usepackage{soul}
\usepackage{cancel}

\usepackage{floatrow}
\usepackage{algpseudocode}

\DeclareNewFloatType{algorithm}{placement=tbp,fileext=loa,name=Algorithm}
\newtheorem{theorem}{Theorem}[section]
\newtheorem{corollary}[theorem]{Corollary}
\newtheorem{proposition}[theorem]{Proposition}

\newtheorem{remark}[theorem]{Remark}
\newtheorem{definition}[theorem]{Definition}

\theoremstyle{definition} 
\theoremstyle{plain} 

\DeclareMathOperator{\grad}{grad}

\DeclareMathOperator{\Span}{span}

\DeclareMathOperator{\reg}{reg}
\DeclareMathOperator{\Res}{Res}
\DeclareMathOperator{\diag}{diag}

\makeatletter
\newcommand*{\rom}[1]{\expandafter\@slowromancap\romannumeral #1@}
\makeatother

\newcommand{\D}{\mathcal{D}}
\newcommand{\C}{\mathbb{C}}

\newcommand{\R}{\mathbb{R}}

\renewcommand{\Re}{\mbox{\rm Re}}

 \newcommand{\ci}{\mathrm{i}} 

\newcommand{\dx}{\hspace{2pt}\mathrm{d}x}
\newcommand{\rmd}{\mathrm{d}}
\newcommand{\rmD}{\mathrm{D}}

\newcommand{\Gdensity}[1]{\calG_{#1}^{\mathrm{dens}}}

\newcommand{\calC}{\mathcal{C}}
 
\newcommand{\calF}{\mathcal{F}} 
\newcommand{\calG}{\mathcal{G}}
 
\newcommand{\calI}{\mathcal{I}} 
 
\newcommand{\calL}{\mathcal{L}} 
\newcommand{\calM}{\mathcal{M}} 
\newcommand{\calN}{\mathcal{N}} 
\newcommand{\calO}{\mathcal{O}}

\newcommand{\calS}{\mathcal{S}}
\newcommand{\calU}{\mathcal{U}}
\newcommand{\calV}{\mathcal{V}} 
\newcommand{\calW}{\mathcal{W}} 

\newcommand{\bfA}{{\bm{A}}}
\newcommand{\bfB}{{\bm{B}}}
\newcommand{\bfD}{{\bm{D}}}
\newcommand{\bfF}{{\bm{F}}}
\newcommand{\bfH}{{\bm{H}}}
\newcommand{\bfI}{{\bm{I}}}
\newcommand{\bfL}{{\bm{L}}}

\newcommand{\bfS}{{\bm{S}}}

\newcommand{\bfGamma}{{\bm{\varGamma}}}

\newcommand{\bfd}{{\bm{d}}}
\newcommand{\bfe}{{\bm{e}}}

\newcommand{\bfm}{{\bm{m}}}
\newcommand{\bfn}{{\bm{n}}}

\newcommand{\bfr}{{\bm{r}}}

\newcommand{\bfu}{{\bm{u}}}
\newcommand{\bfv}{{\bm{v}}}
\newcommand{\bfw}{{\bm{w}}}
\newcommand{\bfx}{{\bm{x}}}

\newcommand{\bfz}{{\bm{z}}}
\newcommand{\bfgamma}{{\bm{\gamma}}}
\newcommand{\bfeta}{{\bm{\eta}}}

\newcommand{\bfxi}{{\bm{\xi}}}
\newcommand{\bfzero}{\bm{0}}

\newcommand{\bbSM}{\mathbb{S}^{\mbox{\tiny$M$}}}
\newcommand{\Tan}{\mathrm{T}}
\newcommand{\Nor}{\mathrm{N}}

\newcommand{\bfHonezero}{\bfH^1_0}
\newcommand{\bfHonezeroD}{\bfH^1_0(\D)}
\newcommand{\bfHminusoneD}{\bfH^{-1}(\D)}
\newcommand{\bfLtwo}{\bfL^2}
\newcommand{\bfLtwoD}{\bfL^2(\D)}
\newcommand{\bfLfour}{\bfL^4}
\newcommand{\bfLfourD}{\bfL^4(\D)}

\newcommand{\spin}{\text{\tiny spin}}

\newcommand{\regs}{\text{\tiny reg}}

\definecolor{mycolor1}{rgb}{0.00000,0.44700,0.74100}%
\definecolor{myGreen}{RGB}{114,175,30} 
\definecolor{my-Green}{RGB}{0,128,0} 
\definecolor{myOrange}{RGB}{225,92,22} 
\definecolor{CadetBlue}{rgb}{0.37, 0.62, 0.63}
\definecolor{BurntOrange}{rgb}{0.8, 0.33, 0.0}
\definecolor{CarnationPink}{rgb}{1.0, 0.65, 0.79}
\definecolor{SeaGreen}{rgb}{0.18, 0.55, 0.34}
\definecolor{PurpleHeart}{rgb}{0.41, 0.21, 0.61}

\begin{document}
\begin{center}
{\Large A Riemannian Optimization Framework \\[0.4em] for Spinor Bose--Einstein Condensates\renewcommand{\thefootnote}{\fnsymbol{footnote}}\setcounter{footnote}{0}
 \hspace{-3pt}\footnote{P.~Henning and L.~Huynh acknowledge the support by the Deutsche Forschungsgemeinschaft (DFG) through the grant 551527112. T.~Stykel was supported through the DFG grant 564828373.}}\\[2em]
\end{center}

\begin{center}
{\large Patrick Henning\footnote[1]{\label{affiliation1}Department of Mathematics, Ruhr University Bochum, DE-44801 Bochum, Germany, \\ e-mail: \textcolor{blue}{patrick.henning@rub.de}, \textcolor{blue}{laura.huynh@rub.de}, \textcolor{blue}{mahima.yadav@rub.de}.}, 
Laura Huynh\textsuperscript{\ref{affiliation1}}, 
Tatjana Stykel\footnote[2]{\label{affiliation2}Institut f\"ur Mathematik \& Centre for Advanced Analytics and Predictive Sciences (CAAPS), Universit\"at Augsburg, Universit\"atsstra{\ss}e~12a, DE-86159 Augsburg, Germany \\ e-mail: \textcolor{blue}{tatjana.stykel@uni-a.de}.}, 
Mahima Yadav\textsuperscript{\ref{affiliation1}}}\\[2em]
\end{center}

\begin{abstract}
 We develop a unified Riemannian optimization framework for computing ground states of spinor Bose--Einstein condensates in the infinite-dimensional setting. This task is formulated as an energy minimization problem subject to nonlinear admissibility constraints. The resulting admissible set generally exhibits both regular and singular structures, which pose challenges for the design of robust and efficient optimization methods. We analyze the well-posedness and symmetry properties of ground states and establish their first-order characterization. We also study the geometry of the admissible set and construct a new retraction that takes this geometry into account and ensures that the optimization iterates remain feasible. Building on this construction, we present a~general Riemannian gradient descent method and investigate several choices of Riemannian metrics designed to account for the underlying structure of the problem. The numerical experiments demonstrate the applicability and computational performance of the proposed geometric optimization schemes and illustrate the influence of the choice of metric on their convergence behavior.
\end{abstract}

\section{Introduction}
Bose--Einstein condensation of ultracold dilute atomic gases with internal (hyperfine) spin degrees of freedom gives rise to \emph{spinor} Bose--Einstein condensates (BECs), whose order parameter is a~vector-valued wave function with $2F+1$ complex components for a condensate of spin~$F$. In the magnetic traps used in the original BEC experiments, the spin of the trapped alkali atoms is frozen along the direction of the confining magnetic field, so that, even though the atoms carry a~nonzero hyperfine spin, they behave as a single-component quantum fluid. This changed in~1998, when the MIT group succeeded for the first time in confining a BEC of $^{23}$Na atoms by purely optical means~\cite{StamperKurn1998}, opening up a new direction in the study of confined dilute atomic gases. Unlike magnetic traps, optical dipole traps confine the atoms independently of their internal state. Consequently, the spin degrees of freedom are essentially free, so all~$2F+1$ hyperfine states can be simultaneously populated, which reveals the spinor nature of the alkali BEC~\cite{Ho1998,OhmiMachida1998}. Due to the rich hyperfine structure of alkali atoms, spinor condensates exhibit a wide range of phenomena studied across several areas of physics, such as skyrmions, Dirac monopoles, knot solitons, and half-vortices  \cite{FaddeevNiemi1997,KawaguchiNittaUeda2008,KhawajaStoof2001,Sadler2006,SavageRuostekoski2003}, which are not found in scalar BEC systems. This development opened great opportunities for the study of dilute quantum gases of atoms, enabling the subsequent experimental study of spin-$1$, spin-$2$, and spin-$3$ condensates. 

Theoretical investigations of spin-$F$ condensates confined in a~bounded domain $\D\subset \R^d$ are commonly based on the mean-field approximation, in which the condensate is described by a~$(2F+1)$-component wave function \mbox{$\bfu=(u_F,u_{F-1},\ldots,u_{-F})$} satisfying a coupled system of Gross--Pitaevskii equations~\cite{BaC13b,BaoCai2018SpinorReview}. Stationary states of this system arise as critical points of the corresponding Gross--Pitaevskii energy functional given by
\begin{equation}\label{eq:general-spin-F-energy}
E(\bfu)
= \int_{\D} \bigg[\frac{1}{2} \sum_{j=-F}^F |\nabla u_j|^2
+ \sum_{j=-F}^F \bigl(V-pj+qj^2\bigr)|u_j|^2
+ \frac{\beta_0}{2}|\rho(\bfu)|^2
+ W_{\spin}^{(F)}(\bfu)\bigg] \dx
\end{equation}
subject to prescribed total mass and magnetization 
\begin{equation}\label{eq:constraints}
\calN(\bfu) :=  \int_{\D}\sum_{j=-F}^F |u_j|^2\,\dx = 1, \qquad 
\calM(\bfu) := \int_{\D}\sum_{j=-F}^F j\,|u_j|^2\,\dx = M,
\end{equation} 
respectively, with $M\in[-F,F]$.
The first term in \eqref{eq:general-spin-F-energy} represents the kinetic energy, while the second term characterizes the
single-particle potential energy determined by the external trapping potential~$V$ and the linear and quadratic Zeeman energy shifts with respective coefficients $p,q\in\R$.
The remaining two terms in \eqref{eq:general-spin-F-energy} describe the spin-independent and spin-dependent interaction energies, respectively. Here, $\beta_0\in\R$ is the spin-independent (particle) interaction strength, 
\[
\rho(\bfu) = \sum_{j=-F}^F |u_j|^2
\]
is the total density associated with $\bfu$,
and $W_{\spin}^{(F)}$ denotes the spin-dependent interaction density, which will be specified for the physically relevant cases $F=1,2,3$ 
in Section~\ref{subsec:spin-F-energy}. 
The mass normalization and magnetization constraints in \eqref{eq:constraints} enforce the conservation of the total mass and longitudinal magnetization of spinor condensates, respectively.   
The ground states of interest are characterized as the global minimizers of $E$ subject to the prescribed conditions~\eqref{eq:constraints}. Ma\-the\-matically, the ground state problem can be formulated as an~infinite-dimensional constrained minimization problem.  Equivalently, the corresponding Euler--Lagrange equations form a~coupled nonlinear eigenvalue system, where the Lagrange multipliers associated with the mass and magnetization constraints appear as eigenvalues, and the ground state is the eigenvector attaining the lowest energy among all solutions of this system. 

The efficient and accurate numerical computation of such ground states has attracted considerable attention, and a variety of methods originally designed for single-component BECs have since been extended to the spinor setting. These include the popular gradient flow with discrete normalization (GFDN) \cite{BaD04}, also known as the imaginary-time evolution method, which was adapted to spin-$1$ and spin-$2$ condensates~\cite{BaoCai2018SpinorReview}. 

For a general spin-$F$ condensate, however, GFDN faces several difficulties. In particular, commonly used time discretizations may converge to spurious stationary states that solve modified Euler--Lagrange equations with time-step-dependent errors, even when the normalization constraints are enforced exactly~\cite{CaiLiu21SISC}. Moreover, componentwise normalization requires determining $2F+1$ projection constants from only two physical constraints, namely mass and magnetization conservation. Existing approaches therefore introduce additional spin-dependent algebraic relations, whose extension from spin-$1$~\cite{BaoLim2008} and spin-$2$~\cite{BaoTangYuan2025} cases to arbitrary spin-$F$ models is far from straightforward. To address these difficulties, Liu and Cai~\cite{CaiLiu21SISC} proposed a gradient flow with Lagrange multipliers (GFLM), in which the Lagrange multipliers are incorporated explicitly into the gradient flow to avoid the aforementioned inconsistency. This approach was subsequently extended to arbitrary integer spin $F$ by Cai and Liu~\cite{CaiLiu21JCOMP}, who also introduced simple and explicit inexact projections that reduce the constraint violations without requiring exact normalization at every step. The resulting semi-implicit time discretization only requires solving a fully decoupled system of linear elliptic equations with constant coefficients at each time step. Complementary results on energy dissipation and global convergence of a semi-implicit normalized gradient flow for rotating two-component BECs (without magnetization) were recently established in~\cite{FengLiuTang2025}.

Building on the GFLM approach and the use of inexact projections, Wu, Liu and Cai~\cite{WuLiuCai2025} developed normalized Sobolev gradient flows and corresponding second-order accelerated variants for spinor BECs. By combining Sobolev-type preconditioning with Nesterov-inspired acceleration, they demonstrated numerically that suitable choices of Sobolev gradients, particularly density-dependent ones, can significantly improve computational efficiency.

A complementary line of research approaches the ground state problem directly through Riemannian optimization. In this direction, Tian et al.~\cite{TiCaWuWe20} formulated the spatially discretized spin-$F$ problem as a finite-dimensional Riemannian optimization problem, constructed several retractions for arbitrary integer spin $F$, and employed an adaptive regularized Newton method combined with multigrid acceleration.
More recently, Huang et al.~\cite{HuangYangTang2026} developed a preconditioned Riemannian conjugate gradient method for spin-$1$ condensates, incorporating suitable vector transports and step-size strategies. Related infinite-dimensional Riemannian optimization frameworks have been developed for rotating single-component BECs \cite{DaP17,FengTang2025} and for multicomponent BECs with individually prescribed component masses~\cite{AltHPS26,HerSY25}.

While these approaches provide a foundation for Riemannian optimization of BEC ground states, the simultaneous mass and magnetization constraints in spinor BECs introduce additional geometric challenges. In the present work, we address these challenges by developing an infinite-dimensional Riemannian optimization framework, with particular emphasis on the potentially singular structure of the admissible set. We characterize the regular and singular states, derive the associated tangent spaces and first-order optimality conditions, and construct a new locally defined $L^2$-normal retraction that preserves both constraints. Building on these results, we formulate a Riemannian gradient descent (RGD) method with line-search step selection on the regular part of the admissible set and investigate a broad family of Riemannian metrics, including adaptive, state-dependent choices. In this way, our approach complements existing gradient-flow and Riemannian optimization methods by providing a unified treatment of the underlying constraint geometry and metric-dependent optimization techniques prior to spatial discretization.

Although our motivating examples are the experimentally relevant spin-$1$, spin-$2$, and spin-$3$ condensates, the abstract framework developed in this paper is formulated for arbitrary integer spin~$F$. In particular, the analysis relies only on the structural properties of the spin-dependent interaction and therefore applies to any spin-$F$ Gross--Pitaevskii model satisfying mild regularity assumptions.

\emph{Outline}. Section~\ref{sec:general-setting} introduces the mathematical setting, the spin-$F$ energy functional, and the relevant interaction models, establishes the existence of ground states, and discusses the symmetry properties of the energy. In Section~\ref{sec:first_order_optimality}, we analyze the regular and singular structures of the admissible set and derive the first-order characterization of ground states. Section~\ref{sec:retraction} constructs and studies a~novel retraction onto the admissible set. Section~\ref{sec:riemannian-gradient-framework} develops a~general RGD framework and examines several choices of metrics, including state-adaptive metrics. Finally, Section~\ref{sec:numerical_experiments} presents the numerical realization and computational experiments demonstrating the performance of the resulting optimization methods.


\section{Mathematical setting}
\label{sec:general-setting}
We first introduce the notation and the functional analytic setting used throughout this work. The original ground state computation problem for spinor BECs is posed on the whole space~$\R^d$. However, owing to the confining external trapping potential, the wave function decays exponentially as $|x|\to\infty$. The problem can therefore be restricted to a~sufficiently large bounded domain $\D\subset\R^d$, with homogeneous Dirichlet boundary conditions imposed on the components of the quantum state along its boundary~$\partial \D$, in accordance with their decay behavior.

For a given spin $F\in\mathbb{N}$, let
$\bfu=(u_{F},\ldots,u_{-F})\,\in \,\bfHonezeroD
:= \bigl[H_0^1(\D;\C)\bigr]^{2F+1}$
denote the complex-valued $(2F+1)$-component wave function of a spin-$F$ BEC. Motivated by the fact that the Gross-Pitaevskii energy functional \eqref{eq:general-spin-F-energy} takes real values for complex-valued wave functions, the Sobolev space $\bfHonezeroD$ and the Lebesgue spaces $\bfLtwoD:=[L^2(\D;\C)]^{2F+1}$ and \mbox{$\bfLfourD:=[L^4(\D;\C)]^{2F+1}$} are considered as real Hilbert spaces. In particular, the real $\bfLtwo$- and $\bfH^1_0$-inner products are given by
\begin{align}
(\bfu,\bfv)_{\bfLtwo}
& := \Re\int_{\D} \bfu \cdot \overline{\bfv}\,\dx
= \Re\int_{\D}\sum_{j=-F}^F u_j\,\overline{v}_j\,\dx
= \sum_{j=-F}^F (u_j,v_j)_{L^2}, \label{eq:L2_inner_product} \\
(\bfu,\bfv)_{\bfHonezero}
& := \Re\int_{\D} \nabla \bfu : \nabla \overline{\bfv}\,\dx
= \Re\int_{\D}\sum_{j=-F}^F (\nabla u_j)^T \nabla \overline{v}_j\,\dx.\label{eq:H10_inner_product}
\end{align}
Moreover, we define the canonical embedding $\calI \colon \bfLtwoD \to \bfHminusoneD$ by \mbox{$\calI \bfv := ( \bfv ,\cdot)_{\bfLtwo}$}, where $\bfHminusoneD$ denotes the dual space of $\bfHonezeroD$.

With the $\bfLtwo$-inner product \eqref{eq:L2_inner_product}, 
the constraint mass and magnetization functionals in \eqref{eq:constraints} can, respectively, be rewritten as
\[
\calN(\bfu)
=\|\bfu\|_{\bfLtwo}^2, \qquad\qquad 
\calM(\bfu)
= (\bfu \bfGamma,\bfu)_{\bfLtwo}
\]
with the diagonal matrix 
$\bfGamma=\diag(F,\ldots,1,0,-1,\ldots,-F)$.
Normalizing the total mass to one and setting the magnetization to $M\in[-F,F]$, the \emph{admissible set} of states is therefore given by 
\[
\bbSM
:=
\left\{
\bfu\in\bfHonezeroD
\enskip : \enskip
\calN(\bfu)=1, \quad
\calM(\bfu)=M
\right\}.
\]
Its geometric structure will be investigated in the subsequent sections.

The linear and quadratic Zeeman potentials $\,-pj\,$ and $\,qj^2\,$ in the energy functional \eqref{eq:general-spin-F-energy} describe the interaction with a homogeneous magnetic field $\bfB=B\bfe_z$ applied along the quantization $z$-axis \cite[Section~IV~(B)]{SKU13}. In the experimentally relevant low-field regime, the Breit--Rabi formulas~\cite{Breit1931Measurement} give the sublevel energies $E_j(B)=-pj+qj^2+\calO(B^3)$, where $p=\calO(B)$ and $q=\calO(B^2)$ depend on the field strength and the atomic species. On the admissible set $\,\bbSM$, the linear Zeeman contribution is constant,
\[
-p\int_{\D}\sum_{j=-F}^F j\,|u_j|^2\,\dx \,=\, -pM,
\]
and therefore does not affect constrained minimizers or critical points. In contrast, the quadratic Zeeman contribution depends on the distribution of mass  among the spin components and thus plays a key role in determining the ground state. We consequently work with the reduced energy
\begin{equation}\label{eq:reduced-spin-F-energy}
E(\bfu)
=
\int_{\D}\bigg[
\frac{1}{2} \nabla\bfu:\nabla\overline{\bfu}
+
\bfu(V\bfI+q\,\bfGamma^2)\cdot \overline\bfu
+
\frac{\beta_0}{2}|\rho(\bfu)|^2
+
W_{\spin}^{(F)}(\bfu)\bigg]
\dx,
\end{equation}
which differs from \eqref{eq:general-spin-F-energy} by $-pM$ on $\,\bbSM$. Here, $\bfI$ denotes the $(2F+1)\times (2F+1)$ identity matrix.

With the admissible set $\,\bbSM$ at hand, 
the ground state problem for the Gross--Pitaevskii energy functional  
$E$ in~\eqref{eq:reduced-spin-F-energy}
is then formulated as the constrained minimization problem 
\begin{equation}
E(\bfu_\star)
=
\min_{\bfu\in\bbSM}E(\bfu).
\label{eq:minE_gs}
\end{equation}
Any $\bfu_\star\in \bbSM$ attaining this minimum is called a~\emph{ground state}. Such states describe the lowest-energy configurations compatible with the prescribed constraints and therefore play a~central role in the analysis of spinor BECs.

%
\subsection{Standing assumptions}
We next collect the standing assumptions on the spatial domain and the physical parameters entering the energy functional $E$, including the trapping potential, the spin-dependent interaction density, and the spin-independent interaction strength.
These assumptions ensure that~$E$ is well defined on the relevant function space and provide a framework for establishing the existence of ground states and studying their properties.
\begin{enumerate}[itemsep=1.5pt, label=\textnormal{(S\arabic*)}, ref=\textnormal{(S\arabic*)}]
\item
\label{ass:domain}
The spatial dimension satisfies $d\in\{1,2,3\}$, and
$\D\subset\R^d$ is a bounded Lipschitz domain.
\item
\label{ass:potential}
The trapping potential is real-valued, non-negative and satisfies
$V\in L^\infty(\D;\R_{\ge0})$.
\item
\label{ass:spin-density}
The spin-dependent interaction density
$W_{\spin}^{(F)}:\C^{1\times(2F+1)}\to\R$ is a real-valued homogeneous polynomial
of degree four. In particular, there exists a constant $C_{\spin}>0$ such~that
\begin{align}
\bigl|W_{\spin}^{(F)}(\bfz)\bigr|
\leq C_{\spin}|\bfz|^4 
\qquad \text{for all }\bfz\in\C^{1\times(2F+1)}.
\label{eq:spin-density-growth}
\end{align}
\item
\label{ass:gauge-invariance}
The spin-dependent interaction density $W_{\spin}^{(F)}$ is invariant under global phase shifts, i.e., 
\[ 
W_{\spin}^{(F)}\bigl(e^{\mathrm{i}\theta}\bfz\bigr)
=
W_{\spin}^{(F)}(\bfz)
\qquad
\text{for all }\bfz\in\C^{1\times(2F+1)}
\text{ and }\theta\in\R.
\]
\item
\label{ass:stability}
The interaction strength $\beta_0\in\R$ is chosen such that 
the total quartic interaction density is non-negative, i.e.,
\[
\frac{\beta_0}{2}|\bfz|^4 + W_{\spin}^{(F)}(\bfz)
\geq 0
\qquad
\text{for all }\bfz\in\C^{1\times(2F+1)}.
\]
\end{enumerate}
Assumptions~\ref{ass:domain} and~\ref{ass:spin-density}, together with the Sobolev embedding $\bfHonezeroD\hookrightarrow \bfLfourD$ (for $d\le3$), ensure that all quartic interaction terms are well defined for every $\bfu\in\bfHonezeroD$. Consequently, the energy functional $E$ in \eqref{eq:reduced-spin-F-energy} is well defined, and the constrained minimization problem \eqref{eq:minE_gs} is, therefore, meaningful.
Assumption~\ref{ass:potential} covers the standard trapping potentials arising on bounded computational domains and guarantees that the potential energy is finite.
Assum\-ption~\ref{ass:spin-density} merely requires that the spin-dependent interaction density is a smooth quartic polynomial that satisfies the growth estimate~\eqref{eq:spin-density-growth}.
Furthermore, Assumption~\ref{ass:gauge-invariance} ensures that the spin-dependent interaction energy is invariant under global phase transformations. This fundamental property of spinor Gross--Pitaevskii models is essential for characterizing the symmetry structure of the energy functional \cite[Section~9]{KaUed12}. Finally, Assumption~\ref{ass:stability} excludes physically unstable parameter regimes in which the energy is unbounded from below and, consequently, no ground state can exist. 

%
\subsection{Spin-dependent interaction density}
\label{subsec:spin-F-energy}

For the physically most common cases $F=1,2,3$, the spin-dependent interaction density $W_{\spin}^{(F)}$ can be expressed in terms of spin and pair amplitudes. Let
$\bfS_{1,k}^F$, $k=-1,0,1$ and $F=1,2,3$, denote the $(2F+1)\times(2F+1)$ spin matrices, and let $\bfS_2^F$, $F=2,3$, and 
$\bfS_{3,k}$, $k=-2,\ldots,2$, denote the real $(2F+1)\times(2F+1)$ matrices associated with the
spin-singlet and spin-quintet pairing channels, respectively; see~\cite{CaiLiu21JCOMP,KaUed12} for their precise form. 
For $\bfu=(u_{F},\ldots,u_{-F})$, the spin-density vector is given by 
\[
\bfF(\bfu)
:=
\begin{bmatrix}
\bfu \hspace{1pt}\bfS_{1,1}^F\hspace{1pt} \bfu^*
&
\bfu \hspace{1pt}\bfS_{1,0}^F\hspace{1pt}\bfu^*
&
\bfu \hspace{1pt}\bfS_{1,-1}^F\hspace{1pt} \bfu^*
\end{bmatrix},
\]
the spin-singlet pair amplitude by
\[
\bfA_{00}(\bfu)
:=
\bfu\hspace{1pt} \bfS_2^F\hspace{1pt}\bfu^T
=
\frac{1}{\sqrt{2F+1}}
\sum_{j=-F}^F (-1)^j u_j u_{-j},
\]
and the spin-quintet pair-amplitude vector by 
\[
\bfA_2(\bfu)
:=
\begin{bmatrix}
\bfu\hspace{1pt} \bfS_{3,2}\hspace{1pt}\bfu^T
&
\bfu \hspace{1pt}\bfS_{3,1}\hspace{1pt}\bfu^T
&
\bfu \hspace{1pt}\bfS_{3,0}\hspace{1pt}\bfu^T
&
\bfu \hspace{1pt}\bfS_{3,-1}\hspace{1pt}\bfu^T
&
\bfu \hspace{1pt}\bfS_{3,-2}\hspace{1pt}\bfu^T
\end{bmatrix},
\]
where $\bfu^T$ and $\bfu^*$ denote, respectively, the transpose and the complex conjugate transpose of~$\bfu$.
Then the spin-dependent interaction density is defined as 
\begin{align}
W_{\spin}^{(F)}(\bfu)
&=
\frac{\beta_1}{2}|\bfF(\bfu)|^2
+
\frac{\beta_2}{2}|\bfA_{00}(\bfu)|^2
+
\frac{\beta_3}{2}|\bfA_2(\bfu)|^2,
\label{eq:interaction_density_123}
\end{align}
where the active interaction channels depend on $F$:
\begin{align*}
\beta_1 \text{ is active},\; \beta_2=\beta_3=0
&\qquad\text{for }F=1,
\nonumber\\
\beta_1, \;\beta_2 \text{ are active},\; \beta_3=0
&\qquad\text{for }F=2,
\nonumber\\
\beta_1,\beta_2,\beta_3 \text{ are active}\qquad\enskip
&\qquad\text{for }F=3.
\end{align*}
In this particular case, the reduced energy
\eqref{eq:reduced-spin-F-energy} takes the form
\begin{align*}
E(\bfu)
=
 \int_{\D}
\bigg[
\frac{1}{2}\nabla\bfu:\nabla\overline{\bfu}
& +
\bfu(V\bfI+q\,\bfGamma^2)\cdot \overline{\bfu}
+
\frac{\beta_0}{2}|\rho(\bfu)|^2
\nonumber\\
& 
+
\frac{\beta_1}{2}|\bfF(\bfu)|^2
+
\frac{\beta_2}{2}|\bfA_{00}(\bfu)|^2
+
\frac{\beta_3}{2}|\bfA_2(\bfu)|^2
\bigg]\dx.
\end{align*}
Note that the spin-dependent interaction density \eqref{eq:interaction_density_123} (in stable parameter configurations) satisfies Assumptions~\ref{ass:spin-density}--\ref{ass:stability}. Indeed, $|\bfF(\bfu)|^2$, $|\bfA_{00}(\bfu)|^2$, and $|\bfA_2(\bfu)|^2$ are homogeneous quartic polynomials in the spinor components, and therefore the growth condition~\ref{ass:spin-density} is satisfied. Moreover,
these terms are invariant under the global phase transformation
$\bfu\mapsto e^{\ci\theta}\bfu$, so that~\ref{ass:gauge-invariance}
holds. Finally, \ref{ass:stability} is not automatic but imposes
restrictions on the interaction parameters~$\beta_i$. For 
the spin-$F$ condensates with $F=1,2,3$,
these conditions are well known and characterize the stable interaction regimes; see, e.g., \cite{BaoCai2018SpinorReview,KaUed12}.

%
\subsection{Existence of ground states and symmetry properties}
\label{subsec:well-posedness-symmetries}

With the constrained variational formulation and the standing assumptions in place, we now turn to the existence of ground states. This requires showing that the energy is bounded from below on the nonempty admissible set $\,\bbSM$ and that its infimum is attained. The corresponding results are established in the following theorem.

\begin{theorem}[Existence of ground states]
\label{thm:existence-ground-state}
Let Assumptions~\ref{ass:domain}--\ref{ass:stability} be fulfilled. Then, for every
$M\in[-F,F]$, the admissible set $\,\bbSM$ is nonempty, the reduced energy
$E$ defined in~\eqref{eq:reduced-spin-F-energy} is bounded from below on
$\,\bbSM$, and there exists a ground state $\bfu_\star\in\bbSM$ satisfying \eqref{eq:minE_gs}.
\end{theorem}

\begin{proof}
    The proof is standard and follows from the direct method in the calculus of variations. For completeness, the arguments are elaborated in Appendix~\ref{app:existence-spin-F}.
\end{proof}
Theorem~\ref{thm:existence-ground-state} guarantees the existence of at least one ground state. In general, however, uniqueness cannot be expected. Indeed, Assumption~\ref{ass:gauge-invariance} implies that the energy is invariant under global phase shifts. More precisely, for every $\theta\in\R$ and every $\bfu\in\bbSM$,
\[
\calN(e^{\ci \theta}\bfu)=\calN(\bfu),
\qquad
\calM(e^{\ci\theta}\bfu)=\calM(\bfu),
\qquad
E(e^{\ci\theta}\bfu)=E(\bfu).
\]
Consequently, if $\bfu_\star$ is a ground state, then every state in the orbit $\{e^{\ci\theta}\bfu_\star\;:\;\theta\in\R\,\}$ is again a~ground state. Hence, uniqueness can at most be expected modulo a global phase factor.

In addition to this global gauge symmetry, spinor BECs possess a second fundamental continuous symmetry. Since the magnetization constraint $\calM(\bfu)=M$ and the Zeeman terms distinguish the $z$-direction as the preferred spin axis, the full spin-rotation symmetry is broken by the external magnetic field. However, rotations about the $z$-axis remain symmetries of the system. They act as $\bfu \mapsto \bfu\,e^{\ci\theta\bfGamma}$ for $\theta\in\R$, i.e., each component $u_j$, $j=-F,\ldots,F$, is multiplied by~$e^{\ci j\theta}$. 

For spin-$F$ interaction models with $F=1,2,3$ introduced in Section~\ref{subsec:spin-F-energy}, this symmetry follows from the rotational invariance of the spin interaction. Indeed, the quantities $|\bfF(\bfu)|^2$, $|\bfA_{00}(\bfu)|^2$, and $|\bfA_2(\bfu)|^2$ are invariant under these rotations
\cite{BaoCai2018SpinorReview,KaUed12}. Motivated by these observations, we impose the following additional standing assumption of \emph{axial spin symmetry}. 
\begin{enumerate}[resume,label=\textnormal{(S\arabic*)},ref=\textnormal{(S\arabic*)}]
\item\label{ass:axial-spin-invariance}
The spin-dependent interaction density is invariant under rotations
about the $z$-axis, i.e.,
\[ 
W_{\spin}^{(F)}
\bigl(\bfz \,e^{\ci\theta\bfGamma}\bigr)
=
W_{\spin}^{(F)}(\bfz)
\qquad
\text{for all } \bfz\in\C^{1\times(2F+1)}
\text{ and }
\theta\in\R.
\] 
\end{enumerate}
Assumptions~\ref{ass:gauge-invariance} and~\ref{ass:axial-spin-invariance} together ensure that the reduced energy functional~\eqref{eq:reduced-spin-F-energy} is invariant
under the two-parameter torus action on $\,\bbSM$ given by
\[
\bfu
\,\mapsto\,
e^{ \ci\,\theta_{\mathrm g}}\, \bfu\,
e^{\ci\,\theta_{\mathrm s}\,\bfGamma},
\qquad
(\theta_{\mathrm g},\theta_{\mathrm s})\in\R\times\R.
\]
Since both transformations preserve the mass and magnetization
constraints, every ground state generates a (possibly lower-dimensional)
orbit consisting entirely of ground states. Thus, uniqueness of the
ground state can only be expected modulo these natural symmetries.

\begin{remark}
For the unconstrained energy functional~\eqref{eq:general-spin-F-energy}, the absence of effective Zeeman terms {\rm(}$p=q=0${\rm)} gives rise to the full spin-rotation symmetry $\mathrm{SO}(3)$, see~\textup{\cite[Section 9.1]{KaUed12}}. Physically, this reflects the fact that no spin direction is preferred when Zeeman splitting is absent, meaning that all spin orientations are energetically equivalent. 
In typical experiments, a~magnetic field applied along the $z$-direction selects this axis as the natural quantization axis, and the magnetization $\mathcal{M}(\boldsymbol{u}) = (\boldsymbol{u}\boldsymbol{\Gamma},\boldsymbol{u})_{\bfLtwo}$ is defined as the projection of the total spin onto this axis.
Crucially, it is the magnetization constraint alone that breaks $\mathrm{SO}(3)$ down to the axial subgroup $\mathrm{SO}(2)$, independently of the values of $p$ and $q$. Consequently, the constrained minimization problem 
possesses the symmetry group $\mathrm{U}(1)\times\mathrm{SO}(2)$ for all values of the Zeeman parameters that modify the energy landscape on the admissible set $\,\bbSM$ without further reducing the symmetry.
\end{remark}

Additional symmetries may arise from specific choices of the trapping potential or in particular parameter regimes. For example, if both the spatial domain and the trapping potential are rotationally symmetric, the energy functional is invariant under the corresponding spatial rotations~\cite{FengTang2025}. Further symmetry enhancement may occur for special choices of the interaction parameters, especially when certain interaction channels are absent. Since these additional symmetries are specific to the underlying physical model and parameter regime, they are not incorporated into the general framework developed here.

%
\section{First-order characterization of ground states}
\label{sec:first_order_optimality}

In this section, we develop the first-order characterization of ground states. To this end, we first study the geometric structure of the admissible set $\,\bbSM$, characterize its regular states and the associated tangent spaces, and identify the complementary class of singular states, which coincide with the pure states in~$\,\bbSM$. The resulting classification is further illustrated for spin-$1$ condensates. We also derive the Euler--Lagrange equations satisfied by regular ground states and briefly discuss their equivalent interpretation as a nonlinear eigenvector problem. This analysis is essential for the construction of the Riemannian optimization methods.

%
\subsection{Regular states and the tangent space}
\label{sec:regular-states}

We begin by examining the geometric structure of the admissible set $\,\bbSM$, which provides the foundation for both the first-order optimality conditions derived in Section~\ref{sec:EL-equations} and the construction of retractions and Riemannian gradients in the subsequent sections. Whether $\,\bbSM$ admits a~smooth manifold structure in a~neighborhood of a~given point depends crucially on the regularity of the constraint map $(\mathcal{N},\mathcal{M})$ at that point. This motivates the following definition.

\begin{definition}[Regular and singular states] \label{def:regular-state}
{\em A~state $\bfu\in\bbSM$ is called \emph{regular} if it is a~regular point of the constraint map $(\mathcal{N},\mathcal{M}): \bfHonezeroD \rightarrow \R\times\R$, i.e., if $\calN'(\bfu)$ and $\calM'(\bfu)$ are linearly independent in $\bfHminusoneD$. Otherwise, $\bfu$ is called a~\emph{singular state}.}
\end{definition}

The following proposition gives an explicit algebraic criterion for a state to be regular in the sense of Definition~\ref{def:regular-state}.
\begin{proposition}\label{prop:reg_of_u_regular_point}
A state $\bfu \in \bbSM$ is regular if and only if
$\reg(\bfu) := \| \bfu\bfGamma\|_{\bfLtwo}^2 \! -\! M^2 \, > 0$.
\end{proposition}
\begin{proof}
By definition, regularity of the state $\bfu \in \bbSM$ amounts to the linear independence of $\mathcal{N}^{\prime}(\bfu)$ and~$\mathcal{M}^{\prime}(\bfu)$.  
Since $\langle \mathcal{N}^{\prime}(\bfu) , \bfw \rangle = 2 \, (\bfu , \bfw)_{\bfLtwo}$ and $\langle \mathcal{M}^{\prime}(\bfu) , \bfw \rangle = 2 \, (\bfu \bfGamma , \bfw)_{\bfLtwo}$, the derivatives $\mathcal{N}^{\prime}(\bfu)$ and $\mathcal{M}^{\prime}(\bfu)$ are linearly independent in $\bfHminusoneD$ if and only if $\bfu$ and $\bfu\bfGamma$ are linearly independent in $\bfLtwoD$, or, equivalently, the Gram matrix given by 
\begin{equation}\label{eq:Gram}
\begin{bmatrix}
(\bfu , \bfu)_{\bfLtwo} & (\bfu \bfGamma , \bfu)_{\bfLtwo} \\
( \bfu \bfGamma, \bfu)_{\bfLtwo} &  (\bfu \bfGamma , \bfu \bfGamma)_{\bfLtwo} 
\end{bmatrix}
=
\begin{bmatrix}
1 & M \\
M & \|\bfu \bfGamma \|_{\bfLtwo}^2
\end{bmatrix}
\end{equation}
is invertible. This is exactly the case if its determinant $\|\bfu\bfGamma\|_{\bfLtwo}^2 - M^2$ is nonzero. Moreover, by the Cauchy-Schwarz inequality and $\| \bfu\|_{\bfLtwo}=1$, we have $M^2=(\bfu \bfGamma,\bfu)_{\bfLtwo}^2 \le \| \bfu\bfGamma\|^2_{\bfLtwo}$, which implies that $\reg(\bfu)<0$ is not possible.
\end{proof}
For any regular state, the submersion theorem \cite{AMR88,Zei-IV} yields a~precise characterization of the tangent space to $\,\bbSM$.
\begin{proposition}
\label{prop:tang-span-reg-points}
Let $\bfu \in \bbSM$ be a \emph{regular} state. Then $\,\bbSM$ is a~smooth manifold near $\bfu$, and the tangent space to $\,\bbSM$ at $\bfu$ is given by
\[
\Tan_{\bfu}\bbSM
\,=\, \ker\big(\calN'(\bfu),\calM'(\bfu)\big)
\,=\, \left\{ \,\bfxi\in\bfHonezeroD \,\, :\,\, (\bfu,\bfxi)_{\bfLtwo}=0, \,\,
(\bfu\bfGamma,\bfxi)_{\bfLtwo}=0 \right\}.
\]
\end{proposition}
\begin{proof}
The result follows directly from the submersion theorem, provided that $\big(\calN'(\bfu),\calM'(\bfu)\big)$ is surjective. For completeness, we verify this in Appendix~\ref{app:tang-space-char}.
\end{proof}

%
\subsection{Pure states and their classification}
\label{sec:pure-states}
At regular points, the admissible set $\,\bbSM$ is locally a smooth submanifold of $\bfHonezeroD$, while at singular points, this smooth structure may break down, giving rise to a~more intricate local geometry of~$\,\bbSM$. Therefore, to provide a suitable characterization of all singular states of $\,\bbSM$, we need to define pure states.

\begin{definition}[Pure state]
A state $\bfu=(u_F,\ldots,u_{-F}) \in \bbSM$ is called \emph{pure} if all but one component vanish, i.e., there exists $j_0 \in \{ -F ,\cdots , F\}$ such that $u_j = 0$ for all \mbox{$j\in\{ -F ,\cdots , F\} \setminus \{ j_0\}$}.
\end{definition}
The following proposition establishes that the set of singular states of $\,\bbSM$ coincides with the set of pure states.
\begin{proposition}
\label{prop:regpoints-are-pure}
A state $\bfu\in\bbSM$ is singular if and only if it is a pure state. 
\end{proposition}
\begin{proof}
Recall that $\bfu\in\bbSM$ is singular if and only if $\bfu$ and $\bfu\bfGamma$ are linearly dependent. If $\bfu$ is singular, then due to $\bfu\neq 0$ by the mass constraint, there exists $\alpha\in\R$ with $\bfu\bfGamma=\alpha\bfu$, i.e., $j\,u_j=\alpha\,u_j$ for all $j\in\{-F,\dots,F\}$. Hence, $u_j\neq0$ implies $j=\alpha$, and since the indices $j$ are pairwise distinct, at most one component of $\bfu$ is nonzero. Therefore, $\bfu$ is pure. Conversely, if~$\bfu$ is pure with a~nonzero component $u_{j_0}$, then $\bfu\bfGamma=j_0\bfu$. Thus, $\bfu$ is singular.
\end{proof}
The following theorem classifies the possible structure of admissible states depending on the magnetization $M$, in agreement with the known results for spin-$1$ and spin-$2$ BECs, cf.~\cite{BaoCai2018SpinorReview,LinChern14}.
\begin{theorem}[Existence and non-existence of pure states depending on magnetization]\mbox{}\\[-7mm]
\label{thrm:exist-nonext-pure-states}
\begin{itemize}
\item[{\rm(i)}] 
If $\bfu\in\bbSM$ is a pure state with nonzero component $u_{j_0}$, then $M=j_0\in\{-F,\dots,F\}$. In particular, if $M\notin\{-F,\dots,F\}$, 
then $\,\bbSM$ contains no pure states.

\item[{\rm(ii)}] 
If $M \in \{ -F ,F\}$, then every $ \bfu \in \bbSM$ is pure with $\| \bfu \|_{\bfLtwo}=\| u_M \|_{L^2}=1$.

\item[{\rm(iii)}] If $M \in \{ -F+1 \dots ,F-1\}$, then $\,\bbSM$ contains both regular and pure states.
\end{itemize}
\end{theorem}
\begin{proof}
(i) If $\bfu\in\bbSM$ is pure, then there exists $j_0\in\{-F,\dots,F\}$ such
that $u_j = 0$ for all \mbox{$j\in\{-F,\ldots,F\}\setminus\{j_0\}$}. 
The mass constraint $\|\bfu\|_{\bfLtwo}^2=\|u_{j_0}\|_{L^2}^2=1$ gives 
\[
M=(\bfu\bfGamma,\bfu)_{\bfLtwo}=j_0\|u_{j_0}\|_{L^2}^2=j_0.
\]

(ii) For any $\bfu \in \bbSM$, we have $0 \le \reg(\bfu)\le F^2 -M^2$. This shows that there are no regular states in $\,\bbSM$ for $M\in\{-F,F\}$.
Then, for any pure state $\bfu\in\bbSM$ with the single nonzero component $u_{j_0}$, we obtain from (i) that $j_0=M$ and hence $\|\bfu\|_{\bfLtwo}=\|u_M\|_{L^2}=1$.

(iii) Let $M\in\{-F+1,\ldots,F-1\}$. A~pure state with unit mass concentrated in the single component with the index $j=M$ obviously belongs to $\,\bbSM$. On the other hand, since $M\neq \pm F$, we can choose two distinct indices \mbox{$j_-,j_+\in\{-F,\ldots,F\}$} with $j_-<M<j_+$. For nonnegative numbers $m_-:=\tfrac{j_+-M}{j_+-j_-}$ and $m_+:=\tfrac{M-j_-}{j_+-j_-}$, we obtain that $m_-+m_+=1$ and $j_{-} \, m_{-} + j_{+} \, m_{+} =M$. 
Then a~state $\bfu$ with the components satisfying
\[
\|u_{j_-}\|_{L^2}^2=m_-,
\qquad
\|u_{j_+}\|_{L^2}^2=m_+,
\qquad
u_j=0 \quad\text{for } j\notin\{j_-,j_+\},
\]
belongs to $\,\bbSM$ and is not pure. Hence, by Proposition~\ref{prop:regpoints-are-pure}, it is a~regular state.
\end{proof}

\begin{remark}[Extremal magnetization] \label{remark:purestates-MF}
For $M=F$, Theorem~\textup{\ref{thrm:exist-nonext-pure-states}} predicts that the admissible set $\,\bbSM$ consists only of pure states. Therefore, it is expressed as
\[
\bbSM =
\{ \bfu=(u_{F},0,\ldots,0)\in\bfHonezeroD
\enskip : \enskip \mathcal{N}_{F}(\bfu):=\|u_{F}\|_{L^2}^2 =1 \}.
\]
Although every point is singular in the above sense, $\bbSM$ is a smooth manifold, namely the unit level set of the submersion $\,\mathcal{N}_{F}(\bfu)$. Hence, the tangent space is everywhere well-defined and is given by
\[
\Tan_{\bfu}\bbSM = \Bigl\{ \bfxi=(\xi_{F},0,\ldots,0)\in\bfHonezeroD \enskip : \enskip (u_{F},\xi_{F})_{L^2}=0 \Bigr\}.
\]
The analogous observation holds for the case $M=-F$.
\end{remark}

For $M=\pm F$, the singularity of pure states is thus only an artifact of the constraint representation since $\calM=M\calN$ holds on all of $\,\bbSM$. For an~interior integer magnetization, the situation is different, as $\,\bbSM$ contains both regular and pure states. The following proposition shows that, for such a~magnetization, the admissible set genuinely fails to be smooth at pure states. In what follows, $\mathbf e_j\in\R^{1\times(2F+1)}$ denotes the $j$-th canonical unit vector with components $(\mathbf e_j)_k=\delta_{jk}$, $k=-F,\ldots,F$.
\begin{proposition}
\label{prop:nonsmooth-pure}
Let $M\in\{-F+1,\dots,F-1\}$ and let $\bfu\in\bbSM$ be a~pure state. Then $\,\bbSM$ is not a~$C^1$-submanifold of $\bfHonezeroD$ in any neighborhood of~$\bfu$.
\end{proposition}
\begin{proof}
By Theorem~\ref{thrm:exist-nonext-pure-states}(i), $\bfu=u_M\mathbf e_M$ with $\|u_M\|_{L^2}=1$. 
Let $\bfgamma(t)=(\gamma_F(t),\dots,\gamma_{-F}(t)) \in \bbSM$ be a~$C^1$-curve with $\bfgamma(0)= \bfu$ and $\bfgamma'(0)=\bfxi = (\xi_F,\dots,\xi_{-F})$. Combining the two constraints yields 
\begin{equation}\label{eq:sum_gamma}
\sum_{j\neq M}(j-M)\,\|\gamma_j(t)\|_{L^2}^2=0.
\end{equation}
Since $\gamma_j(0)=0$ for $j\neq M$, the Taylor expansion of $\gamma_j(t)$ around $t=0$ gives $\gamma_j(t)=t\,\xi_j+o(t)$ in $L^2(\D;\C)$. Then, inserting these expansions  into \eqref{eq:sum_gamma}, dividing by $t^2$, and letting $t\to0$, we obtain 
\begin{align}
\sum_{j\neq M}(j-M)\,\|\xi_j\|_{L^2}^2=0 .
\label{eq:second-order-tangent-condition}
\end{align}

Next, we choose $0\neq\varphi\in H_0^1(\D;\C)$ and define the two curves 
\[
\bfgamma_\pm(t):=\frac{t\varphi\,\mathbf e_{M+1}+u_M\mathbf e_M\pm t\varphi\,\mathbf e_{M-1}}{\sqrt{1+2t^2\|\varphi\|_{L^2}^2}}  \quad \mbox{with} \quad \bfgamma_\pm'(t)
=\frac{\varphi\,\mathbf e_{M+1}-2t\|\varphi\|_{L^2}^2\,u_M\mathbf e_M\pm\varphi\,\mathbf e_{M-1}}{\bigl(1+2t^2\|\varphi\|_{L^2}^2\bigr)^{3/2}} .
\]
Then $\bfgamma_\pm(t)\in\bbSM$, $\bfgamma_\pm(0)=\bfu$, and $\bfgamma_\pm'(0)=\varphi\,\mathbf e_{M+1}\pm\varphi\,\mathbf e_{M-1}$. 
The sum of these two admissible directions, $2\varphi\,\mathbf e_{M+1}$, 
cannot be the tangent vector of any admissible $C^1$-curve, since 
it violates~\eqref{eq:second-order-tangent-condition}. Thus, the set of admissible curve directions is not a vector space. Consequently,~$\,\bbSM$ cannot be a $C^1$-manifold near $\bfu$.
\end{proof}

For $M=\pm F$, all coefficients $j-M$ in~\eqref{eq:second-order-tangent-condition} have the same sign, so~\eqref{eq:second-order-tangent-condition} forces $\xi_j=0$ for $j\neq M$. Hence, the set of admissible directions is linear, in accordance with Remark~\ref{remark:purestates-MF}.

Theorem~\ref{thrm:exist-nonext-pure-states} 
provides a~useful characterization of the ground states. Pure ground states occur only for integer magnetization, and for \mbox{$M\in\{-F+1,\dots,F-1\}$}, a~ground state may a~priori be of either type. Finding a~pure ground state reduces  
to computing a~minimizer of a~single-component Gross-Pitaevskii energy functional subject only to the normalization constraint, since the magnetization constraint is satisfied by construction. Moreover, for the extremal magnetization $M\in\{-F,F\}$, 
a~ground state is necessarily pure and, under suitable assumptions on the interaction coefficient, is known to be unique up to a constant complex
phase. Corresponding uniqueness results for the spin-$1$ and spin-$2$
condensates can be found in
\cite[Theorems~4.1 and~5.1]{BaoCai2018SpinorReview}. The following proposition extends these results to the present abstract setting.

\begin{proposition}[Uniqueness for extremal magnetization]
\label{prop:uniqueness-extremal-magnetization}
Let Assumptions~\ref{ass:domain}--\ref{ass:stability} be fulfilled, and let $M\in\{-F,F\}$. Suppose further that there exists $\kappa_{M}\in\R$ such that
\begin{align}
W_{\spin}^{(F)}(z\,\mathbf{e}_{M})
\,=\,
\frac{\kappa_{M}}{2}\,|z|^4
\qquad
\text{for all }z\in\C.
\label{eq:pure-state-interaction-reduction}
\end{align}
Then the ground state $\bfu_\star\in\bbSM$ is unique up to a constant complex phase. More precisely, there exists a unique nonnegative
function $\phi_{M}\in H_0^1(\D;\R)$ with $\|\phi_{M}\|_{L^2}=1$ such that every ground state is of the
form
\[
\bfu_\star
\,=\,
e^{\ci\theta}\,
\phi_{M}\,\mathbf{e}_{M},
\qquad
\theta\in\R.
\]
Moreover, $\phi_{M}$ is strictly positive in $\,\D$.
\end{proposition}
\begin{proof}
For $M\in \{ -F,F\}$, Theorem~\ref{thrm:exist-nonext-pure-states}(ii) implies that every admissible state $\bfu\in\bbSM$ can be written as $\bfu=u\,\mathbf{e}_{M}$ with $u\in H_0^1(\D;\C)$ and $\|u\|_{L^2}=1$. By \eqref{eq:pure-state-interaction-reduction}, the reduced energy becomes
\[
E(u\,\mathbf e_M)
= E_{M}(u) :=
\int_{\D}
\left[
\frac12 |\nabla u|^2
+
\bigl(V+qF^2\bigr)|u|^2
+
\frac{\beta_0+\kappa_{M}}{2} \, |u|^4
\right]\dx
\]
with $\beta_0 + \kappa_{M} \ge0$ due to Assumption \ref{ass:stability}.
For this scalar problem, the existence of a minimizer and the uniqueness of the nonnegative normalized minimizer $\phi_M$, which satisfies $\phi_M>0$ in $\D$ by the strong maximum principle, are classical; see \cite[Lemma~2]{CCM10}. In particular, if $u$ is a minimizer, the diamagnetic inequality $|\nabla |u||\leq|\nabla u|$ a.e. in $\D$ implies that $E_M(|u|) \leq E_M(u)$. Hence, $|u|$ is a minimizer as well, and uniqueness yields $|u|= \phi_M>0$. Equality $E_M(u) = E_M(|u|)$ then forces $|\nabla |u|| = |\nabla u|$ a.e. in $\D$, which, since $|u|>0$, implies $u=e^{\ci \theta} \phi_M$ for a~constant $\theta \in \mathbb{R}$.
\end{proof}

Note that for spin-$F$ condensates with $F=1,2,3$, introduced in Section~\ref{subsec:spin-F-energy}, condition~\eqref{eq:pure-state-interaction-reduction} holds automatically. Indeed, for $M\in \{ -F,F\}$, a fully polarized state $u\,\mathbf{e}_M$ satisfies
\[
|\bfF(u\,\mathbf e_M)|^2=F^2|u|^4,
\qquad
\bfA_{00}(u\,\mathbf e_M)=0,
\qquad
\bfA_2(u\,\mathbf e_M)=0,
\]
so that $W_{\spin}^{(F)}(u\,\mathbf e_M) = \frac{\beta_1F^2}{2}|u|^4$, i.e., \eqref{eq:pure-state-interaction-reduction} holds with $\kappa_M=\beta_1F^2$.

%
\subsection{\texorpdfstring{Illustration of the characterization for spin-$1$ models}{Illustration of the characterization for spin-1 condensates}}
\label{subsec:tangent-space-spin-1}

To illustrate the geometry of $\,\bbSM$ described by Theorem~\ref{thrm:exist-nonext-pure-states}, Remark~\ref{remark:purestates-MF}, and Proposition~\ref{prop:nonsmooth-pure}, we consider spin-$1$ condensates and a~three-dimensional (3D) toy model, in which each  $\bfu \in \bbSM$ is identified with a three-component toy state $\bfu = (u_{1},u_0,u_{-1}) \in \R^{1\times 3}$. The constraints then read
\[
\calN(\bfu) = u_{1}^2 + u_0^2 + u_{-1}^2 = 1,\qquad
\calM(\bfu) = u_{1}^2 - u_{-1}^2 = M\in [-1,1]. 
\] 
In this model, $\,\bbSM$ can therefore be visualized by intersecting the sphere in $\R^3$ (representing the constraint $\calN(\bfu) = 1$) with a~hyperbolic cylinder in $\R^3$ (representing the constraint \mbox{$\calM(\bfu) = M$}).

\begin{figure}[h]
 \centering
 \begin{subfigure}[t]{0.25\textwidth}
 \centering
 \includegraphics[width=1.\textwidth]{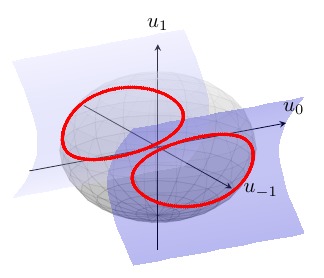}
 \caption{$M=-\tfrac{1}{2}$}
 \end{subfigure}
 \hspace*{30pt}
 \begin{subfigure}[t]{0.25\textwidth}
 \centering
 \includegraphics[width=1.\textwidth]{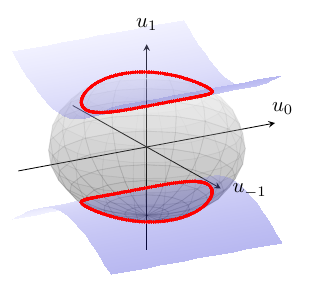}
 \vspace{-1.2em}
 \caption{$M=\tfrac{1}{2}$}
 \end{subfigure}
 \caption{Model geometry of the admissible set for non-integer magnetizations in the spin-$1$ case. The gray surface represents the mass constraint, the blue surface the magnetization constraint, and the red set their intersection~$\,\bbSM$. (a) For $M=-\tfrac{1}{2}$,  the intersection consists of two disjoint smooth closed curves (red), so it is a~smooth manifold without singularities. (b) For $M=\tfrac{1}{2}$, the behavior is the same, with the roles of $u_1$ and $u_{-1}$ interchanged.}
 \label{fig:magnetization-half}
 \end{figure}

According to Theorem~\ref{thrm:exist-nonext-pure-states}, for any non-integer magnetization $M$, $\,\bbSM$ is a smooth manifold consisting only of regular points. This is illustrated exemplarily for $M=-\tfrac{1}{2}$ and $M=\tfrac{1}{2}$ in Figure \ref{fig:magnetization-half}, where the blue shape is the hyperbolic cylinder and the intersection (in red) can be identified with $\,\bbSM$ consisting of two closed smooth curves in each case. 

\setlength{\intextsep}{10pt}
\vspace{-5pt}

\begin{figure}[t!]
\vspace*{-10pt}
 \centering
 \begin{subfigure}[t]{0.25\textwidth}
 \centering
 \includegraphics[width=1.\textwidth]{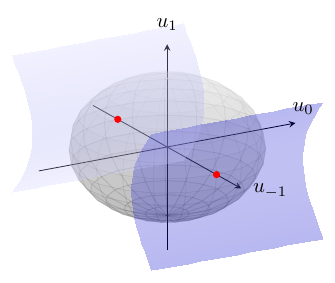}
 \caption{$M=-1$}
 \end{subfigure}
 \hfill
 \begin{subfigure}[t]{0.25\textwidth}
 \centering
 \includegraphics[width=1.\textwidth]{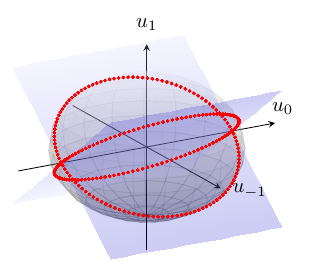}
 \caption{$M=0$}
 \end{subfigure}
 \hfill
 \begin{subfigure}[t]{0.25\textwidth}
  \centering
 \includegraphics[width=1.\textwidth]{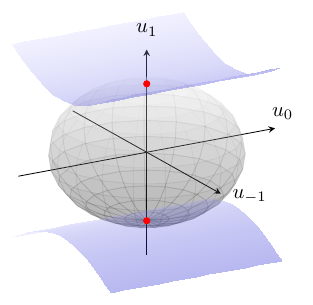}
 \vspace{-1.2em}
 \caption{$M=1$}
 \end{subfigure}
 \caption{Model geometry of the admissible set for integer magnetizations in the spin-$1$ case. The gray surface represents the mass constraint, the blue surface the magnetization constraint, and the red set their intersection~$\,\bbSM$. (a) and~(c) For $M=\pm1$, the intersection reduces to two individual points, both of which are pure states. (b) For $M=0$, the intersection consists of two smooth branches that cross at the pure state $(0, u_0, 0)$ with $u_0=\pm1$. }
 \label{fig:integer-magnetization}
 \end{figure}
 
For decreasing $M\to -1$, the curves wander on the surface of the sphere along the $u_{-1}$-axis until they degenerate into single points for $M=-1$.  Similarly, for increasing $M \rightarrow 1$, we observe that the curves wander along the $u_1$-axis until they degenerate for $M=1$. These two degenerate cases are separately depicted in Figure~\ref{fig:integer-magnetization}(a) and~(c). Since the 3D toy model of~$\,\bbSM$ collapses into single points, only pure states are admissible, although $\,\bbSM$ is still a smooth manifold. Again, this is predicted by Theorem~\ref{thrm:exist-nonext-pure-states} for $F=1$. Note that in the actual infinite-dimensional setting, the single points represent entire sets of pure states.

For $M=0$, the toy admissible set consists of two smooth curves that intersect at two poles, where $u_1=u_{-1}=0$ and $u_0 = \pm 1$; see Figure~\ref{fig:integer-magnetization}(b). The intersection points are the two singularities that correspond to the predicted pure states. At these points, $\,\bbSM$ is no longer a~smooth manifold (cf. Proposition~\ref{prop:nonsmooth-pure}). Away from the two intersection points, the admissible set is smooth and consists only of regular points.

%
\subsection{Euler--Lagrange equations and Lagrange multipliers}
 \label{sec:EL-equations}

We now return to the general spin-$F$ setting and derive the Euler--Lagrange equations that characterize ground states at the regular points of $\,\bbSM$. To this end, we introduce the Lagrangian
\[
\calL(\bfu,\lambda,\mu) 
	= E(\bfu) 
    - \frac{\lambda}{2}  \big(\mathcal{N}(\bfu)-1\big)
    - \frac{\mu}{2} \big(\mathcal{M}(\bfu)-M\big)
\]
with the Lagrange multipliers $\lambda, \mu\in\R$, referred to as the \emph{chemical} and \emph{magnetic potentials}, respectively. Its derivative with respect to $\bfu$ in direction $\bfw\in\bfHonezeroD$ is given by 
\begin{align*}
\rmD_\bfu \calL(\bfu,\lambda,\mu)[\bfw]
    = \langle E'(\bfu), \bfw\rangle
        -\lambda(\bfu,\bfw)_{\bfLtwo}  
        -\mu (\bfu \bfGamma,\bfw)_{\bfLtwo}.
\end{align*}
By the Lagrange multiplier theorem~\cite[Section~9.3]{Luenberger1969}, if $\bfu$ is a local minimizer of $E$ on $\bbSM$ and is a~regular state in the sense of Definition~\ref{def:regular-state}, then there exist $\lambda, \mu \in \mathbb{R}$ with $\rmD_\bfu \calL(\bfu,\lambda,\mu)[\bfw] =0$. Together with the constraints, this yields the Euler--Lagrange equations in the form of a \emph{nonlinear eigenvector problem}: find $\bfu\in\bbSM$ and $\lambda,\mu\in\R$ such that 
\begin{equation}\label{eq:nlevp}
 \langle E^{\prime}(\bfu), \bfw\rangle 
    = (\bfu (\lambda \bfI+\mu\bfGamma),\bfw)_{\bfLtwo} \qquad \text{for all } \bfw \in \bfHonezeroD.
\end{equation}
We call a triple $(\bfu,\lambda,\mu) \in \bbSM \times \mathbb{R} \times \R$ satisfying~\eqref{eq:nlevp}, a \emph{constrained critical point} of $E$, and refer to $\bfu$ as an eigenvector and to the diagonal entries of $\lambda \bfI+\mu\bfGamma$ as the corresponding eigenvalues.

Given a~regular constrained critical point $\bfu$, the corresponding Lagrange multipliers can be determined by testing in \eqref{eq:nlevp} with $\bfw=\bfu$ and $\bfw=\bfu \bfGamma$, respectively, and then solving the resulting $2\times2$ linear system for $(\lambda,\mu)$ to obtain
\begin{equation}
\label{eq:lam_mu}
\lambda = \frac{\| \bfu\bfGamma \|_{\bfLtwo}^2 \langle E^{\prime}(\bfu), \bfu\rangle 
-M\langle E^{\prime}(\bfu), \bfu\bfGamma \rangle}{\| \bfu\bfGamma \|_{\bfLtwo}^2 - M^2},\qquad 
\mu =  \frac{\langle E^{\prime}(\bfu), \bfu\bfGamma \rangle -M\langle E^{\prime}(\bfu), \bfu\rangle}{\| \bfu\bfGamma \|_{\bfLtwo}^2 - M^2}. 
\end{equation}
These explicit expressions for the Lagrange multipliers not only clarify the structure of the constraint stationary problem but also facilitate the numerical treatment of spin-$F$ condensates.  


\section{\texorpdfstring{$\bfLtwo$-normal retraction}{L2-normal retraction}}
\label{sec:retraction}

The first-order characterization in the previous section provides the geometric foundation for the construction of Riemannian optimization methods. In a nutshell, each iteration starts from a regular state $\bfu\in\bbSM$ and takes a step along a tangent direction $\bfd\in\Tan_{\bfu}\bbSM$. However, the point $\bfu+\bfd$ no longer satisfies the constraints in general and must therefore be retracted onto the admissible set $\,\bbSM$ by a suitable mapping. This \emph{retraction} maps each pair $(\bfu,\bfd)$ with $\bfu\in\bbSM$ and $\bfd\in\Tan_{\bfu}\bbSM$ to a~point on the admissible set $\,\bbSM$ close to~$\bfu +\bfd$. Retractions serve as a~computationally inexpensive local approximation of the Riemannian exponential map and keep the iterates feasible. In this section, we construct a natural retraction on $\,\bbSM$ for arbitrary spin $F$, establish its first-order consistency, and discuss its practical realization. It complements retractions proposed for spin-$1$
\cite{BaoCai2018SpinorReview,BCZ13,BaoLim2008,BaW07,CaiLiu21SISC},
spin-$2$ \cite{BaoCai2018SpinorReview}, and general spin-$F$
condensates~\cite{CaiLiu21JCOMP,TiCaWuWe20}. 

Let $\bfu \in \bbSM$ be a~regular state. By Proposition~\ref{prop:tang-span-reg-points}, the tangent space $\Tan_{\bfu}\bbSM$ is the \mbox{$\bfLtwo$-or}\-tho\-go\-nal
complement of the normal directions $\bfu$ and $\bfu\bfGamma$. Hence, we have the direct decomposition
\begin{equation}
\bfHonezeroD
=
\Tan_{\bfu}\bbSM
\oplus
\Nor_{\bfu}\bbSM
\label{eq:direct_sum}
\end{equation}
with the $\bfLtwo$-normal space $\Nor_{\bfu}\bbSM = \Span\{\bfu,\bfu\bfGamma\}$.
Since tangent steps \emph{preserve} the constraints to the first order, any constraint violation of $\bfu+\bfd$ should be corrected only in the normal directions, which are exactly the directions that change mass and magnetization. This motivates the following retraction.
\begin{theorem}[$\bfLtwo$-normal retraction]\label{th:retraction}
Let $\bfu\in\bbSM$ be a regular state. Then there exists a~neighborhood $\,\calU\subset \Tan_{\bfu}\bbSM$ of the origin $\bfzero_\bfu\in\Tan_{\bfu}\bbSM$ and a~unique smooth map $\bfeta_{\bfu}: \calU \to \Nor_{\bfu}\bbSM$
such that $\bfu + \bfd + \bfeta_{\bfu}(\bfd)\in \bbSM$ and $\bfeta_{\bfu}(\bfd)=\calO\big(\|\bfd\|_{\bfHonezero}^2\big)$ for all $\bfd\in \calU$. Moreover,
the map $R_{\bfu}:\calU\subset\Tan_{\bfu}\bbSM\to\bbSM$ given by
\begin{equation}
\label{eqn:def-retraction}
R_{\bfu}(\bfd) = \bfu + \bfd + \bfeta_{\bfu}(\bfd)
\end{equation}
defines a~retraction on $\,\bbSM$ at~$\bfu$.
\end{theorem}
\begin{proof}
 Let $\calC=(\calN,\calM)$. Since $\calN$ and $\calM$ are continuous quadratic forms, the map $\calC$ is smooth on $\bfHonezeroD$. Since $\bfu$ is regular,  Proposition~\ref{prop:tang-span-reg-points} yields that $\calC'(\bfu)$ is surjective with kernel $\Tan_{\bfu}\bbSM$. By \eqref{eq:direct_sum}, its restriction $\calC^{\prime}(\bfu)\big|_{\Nor_{\bfu}\bbSM}$
is therefore an~isomorphism onto $\R\times \R$. Define 
\[
\calF(\bfd,\bfeta)
:= \calC(\bfu + \bfd + \bfeta) - (1,M),
\qquad \bfd \in \Tan_{\bfu}\bbSM,\ \bfeta \in \Nor_{\bfu}\bbSM.
\]
Then $\calF(\bfzero_\bfu,\bfzero_\bfu)=(0,0)$, and $\rmD_\bfeta \calF(\bfzero_\bfu,\bfzero_\bfu) = \calC^{\prime}(\bfu)\big|_{\Nor_{\bfu}\bbSM}$ is invertible.
By the implicit function theorem in Banach spaces, there exist neighborhoods $\,\calU\subset\Tan_\bfu\bbSM$ and $\calW\subset \Nor_\bfu\bbSM$
of~$\bfzero_\bfu$, and a~unique smooth map $\bfeta_{\bfu}:\calU\to\calW$ such that $\calF(\bfd,\bfeta_{\bfu}(\bfd))=(0,0)$ for all $\bfd \in \calU$.
Hence, in the neighborhood $\,\calU$, the map $\bfeta_{\bfu}$ is implicitly defined by the conditions
\begin{equation}\label{eq:three_properties_eta} 
\calC(\bfu + \bfd + \bfeta_{\bfu}(\bfd)) = (1,M),
\qquad
\bfeta_{\bfu}(\bfd)\in \Nor_{\bfu}\bbSM,
\qquad
\bfeta_{\bfu}(\bfzero_\bfu)=\bfzero_\bfu.
\end{equation}
Since $\bfeta_{\bfu}$ is smooth by construction, it is in particular Fr\'echet differentiable at $\bfd \in \calU$ with $\bfeta_{\bfu}^{\prime}(\bfd) : \Tan_{\bfu}\bbSM \rightarrow \Nor_{\bfu}\bbSM$. Then  differentiating the first equation in \eqref{eq:three_properties_eta} 
at $\bfd=\bfzero_\bfu$ in a~direction $\bfxi \in  \Tan_{\bfu}\bbSM$ yields
\[
(0,0) = \langle \calC^{\prime}(\bfu) , \bfxi + \bfeta_{\bfu}^{\prime}(\bfzero_\bfu)[\bfxi] \rangle =  \langle \calC^{\prime}(\bfu) , \bfeta_{\bfu}^{\prime}(\bfzero_\bfu)[\bfxi] \rangle.
\]
Since $ \bfeta_{\bfu}^{\prime}(\bfzero_\bfu)[\bfxi] \in \Nor_{\bfu}\bbSM$ and $\calC^{\prime}(\bfu)\big|_{\Nor_{\bfu}\bbSM}$ is injective, we conclude that $ \bfeta_{\bfu}^{\prime}(\bfzero_\bfu)[\bfxi] =\bfzero_\bfu$. This implies that $\bfeta_{\bfu}^{\prime}(\bfzero_\bfu)$ is the null mapping on $\Tan_{\bfu}\bbSM$, and hence, we have 
\[
\bfeta_{\bfu}(\bfd)=\bfeta_{\bfu}(\bfzero_\bfu)+\bfeta_{\bfu}'(\bfzero_\bfu)[\bfd]+\calO\big(\|\bfd\|_{\bfHonezero}^2\big)=\calO\big(\|\bfd\|_{\bfHonezero}^2\big).
\]

It is remains to show that the map $R_\bfu$ defined in \eqref{eqn:def-retraction} provides a~retraction on $\,\bbSM$ at~$\bfu$.  
Obviously, this map is smooth and $R_\bfu(\bfzero_\bfu)=\bfu$. Furthermore, for every $\bfd\in \Tan_{\bfu}\bbSM$, we obtain that
\[
\frac{\rmd}{\rmd\tau} R_{\bfu}(\tau\bfd)\Big|_{\tau=0}
= \frac{\rmd}{\rmd\tau} \left( \bfu+\tau\bfd+\bfeta_{\bfu}(\tau\bfd) \right)\Big|_{\tau=0} 
= \bfd+\bfeta_{\bfu}'(\bfzero_\bfu)[\bfd] = \bfd.
\]
This completes the proof.
\end{proof}
Theorem~\ref{th:retraction} implies that the retraction $R_\bfu$ satisfies the first-order consistency property
$R_{\bfu}(\bfd) = \bfu + \bfd + \calO\big(\|\bfd\|_{\bfHonezero}^2\big)$. Then we have
\[
\frac{\rmd}{\rmd\tau}
E\bigl(R_{\bfu}(\tau\bfd)\bigr)\Big|_{\tau=0}
=
\langle E'(\bfu),\bfd\rangle
\qquad
\text{for all }
\bfd\in\Tan_{\bfu}\bbSM.
\]
Consequently, differentiating the energy along the retraction agrees, to
first order, with differentiating along tangent directions. This
property is fundamental for the later construction of the Riemannian gradient.

\begin{remark}\label{rem:orthographic_retraction}
The $\bfLtwo$-normal retraction~$R_{\bfu}$ in Theorem~\textup{\ref{th:retraction}} is the infinite-dimensional analogue of the \emph{orthographic retraction} introduced in~\textup{\cite[Lemma~20]{AbsM12}} for embedded submanifolds of Euclidean spaces. In both cases, a tangent step is corrected by a~normal displacement, determined implicitly by the constraints. In the finite-dimensional setting, orthographic retractions are proved to be of second order \textup{\cite[Theorem~22 \& Example~23]{AbsM12}}. One can show analogously that the curve $t\mapsto R_{\bfu}(t\bfd)$ has vanishing covariant acceleration at $t=0$ with respect to the $\bfLtwo$-metric, so~$R_{\bfu}$ is the second-order retraction. Since the optimization methods developed below are of first order and rely on more general {\rm(}adaptive{\rm)} Riemannian metrics, we do not pursue this further.
\end{remark}

Let us now discuss the practical realization of the implicit retraction in Theorem~\ref{th:retraction}. First, note that due to $\bfeta_{\bfu}(\bfd)\in\Nor_{\bfu}\bbSM
= \Span\{\bfu,\bfu\bfGamma\}$, the correction term $\bfeta_{\bfu}(\bfd)$ in \eqref{eqn:def-retraction} can be written as
\begin{equation}\label{eq:eta_ab}
\bfeta_{\bfu}(\bfd)
=
-a_{\bfu}(\bfd)\,\bfu
-b_{\bfu}(\bfd)\,\bfu\bfGamma,
\end{equation}
where the coefficients $a_{\bfu}(\bfd), b_{\bfu}(\bfd)\in\R$ are uniquely determined by the equations
\begin{align}
\calN\!\left(
\bfu+\bfd
-a_{\bfu}(\bfd)\bfu
-b_{\bfu}(\bfd)\bfu\bfGamma
\right)
\,-\, 1\; & = 0, \label{eq:Nab}\\
\calM\!\left(
\bfu+\bfd
-a_{\bfu}(\bfd)\bfu
-b_{\bfu}(\bfd)\bfu\bfGamma
\right)
-M & = 0. \label{eq:Mab}
\end{align}
Given $\bfu\in\bbSM$ and $\bfd\in\Tan_\bfu\bbSM$, both equations are quadratic polynomials in $a_{\bfu}(\bfd)$ and $b_{\bfu}(\bfd)$. Their coefficients involve a small number of $\bfLtwo$-inner products of $\bfu\bfGamma$, $\bfu+\bfd$, and $(\bfu+\bfd)\bfGamma$, which need to be computed only once. The resulting system~\eqref{eq:Nab} and~\eqref{eq:Mab} can then be solved by Newton's method (Appendix~\ref{app:Newton}), which typically converges to machine precision in very few iterations. Consequently, the computational cost of the retraction is negligible compared with that of evaluating the energy and its gradient. The local unique solvability of~\eqref{eq:Nab} and~\eqref{eq:Mab} in a neighborhood of~$(0,0)$ is ensured by the following proposition, which also justifies initializing Newton's method with the starting value~$(0,0)$.
\begin{proposition}[Local representation of the normal correction]
\label{prop:local-normal-correction}
Let $\bfu\in\bbSM$ be regular. Then there exist neighborhoods
$\,\calU\subset\Tan_{\bfu}\bbSM$ of $\,\bfzero_\bfu$ and
$\calV\subset\R\times\R$ of $(0,0)$ such that, for every $\bfd\in \calU$, there exists a unique pair $\bigl(a_{\bfu}(\bfd),b_{\bfu}(\bfd)\bigr)\in \calV$
satisfying \eqref{eq:Nab} and \eqref{eq:Mab}. 
Moreover, the mapping $\bfd \mapsto\big(a_{\bfu}(\bfd),b_{\bfu}(\bfd)\big)$ is smooth, and the correction $\bfeta_{\bfu}(\bfd)$ in Theorem~\textup{\ref{th:retraction}} is given by~\eqref{eq:eta_ab}.
\end{proposition}

\begin{proof}
Since $\bfu\in\bbSM$ is regular, $\bfu$ and $\bfu\bfGamma$ form a~basis of $\Nor_\bfu\bbSM$. Hence, $\jmath(a,b):=-a\bfu-b\bfu\bfGamma$ is a~linear isomorphism from $\R\times\R$ onto $\Nor_\bfu\bbSM$. Let $\,\calU$ and $\calW$ be the neighborhoods from the proof of Theorem~\ref{th:retraction} and set $\calV:=\jmath^{-1}(\calW)$. Then $(a,b)\in\calV$ solves~\eqref{eq:Nab} and~\eqref{eq:Mab} if and only if $\bfeta=\jmath(a,b)\in\calW$ satisfies $\calF(\bfd,\bfeta)=(0,0)$ for all $\bfd\in \calU$, which by Theorem~\ref{th:retraction} holds exactly for $\bfeta=\bfeta_\bfu(\bfd)$. This gives existence, uniqueness, and smoothness via $(a_\bfu,b_\bfu)=\jmath^{-1}\circ\bfeta_\bfu$. 
\end{proof}

\begin{remark}[Regularity check]
Since the $\bfLtwo$-normal retraction is constructed only at regular states, regularity should be monitored  during the numerical iteration by verifying the condition \mbox{$\operatorname{reg}(\bfu)\! = \!\|\bfu\bfGamma\|_{\bfLtwo}^2\!-M^2\! >0$}. As the set of regular states is open, sufficiently small retraction steps preserve regularity. In practice, evaluating $\operatorname{reg}(\bfu)$ at each trial iterate and accepting only steps for which it remains above a prescribed tolerance provides an~inexpensive safeguard against approaching the singular part of the admissible set $\,\bbSM$.
\end{remark}


\section{Riemannian gradient framework}
\label{sec:riemannian-gradient-framework}

The geometric characterization of the admissible set $\,\bbSM$ and the retraction constructed in the preceding sections provide the basic ingredients for Riemannian optimization. It remains to specify a~suitable tangent descent direction. In a~RGD method, this direction is determined by the derivative of the energy together with a~metric on the underlying manifold. The metric is not merely a geometric auxiliary object: it determines which direction is regarded as the direction of steepest descent and may be chosen to incorporate information about the differential operator and the
nonlinear interaction terms appearing in the energy. We therefore develop the Riemannian gradient for a~general family of state-dependent metrics, which yields a~unified framework including fixed metrics such as the $\bfHonezero$-metric as well as adaptive choices tailored to the current state. 

%
\subsection{Riemannian metrics and gradients}
\label{subsec:riemannian-metrics-gradients}
To motivate the construction, recall that the derivative
$E'(\bfu)\in\bfHminusoneD$ is a~continuous linear functional and hence
does not by itself define a~direction in~$\bfHonezeroD$. A~gradient is
obtained only by representing $E'(\bfu)$ with respect to a~chosen inner product, so the notion of steepest descent depends on the underlying metric. A~metric that reflects the dominant linear and nonlinear contributions of the energy can produce substantially better-scaled search directions than a~fixed reference metric. We therefore consider a~family of state-dependent \emph{metric operators} 
\[
\calG_{\bfu}:\bfHonezeroD\to\bfHminusoneD,
\qquad
\bfu\in\bbSM_{\regs},
\]
where $\,\bbSM_{\regs}:=\{\bfu\in\bbSM:\ \reg(\bfu)>0\}$ denotes the regular part of $\,\bbSM$. As $\bfHonezeroD$ consists of complex-valued functions but is regarded as a~real Hilbert space, the operators $\calG_\bfu$ are real-linear. We make the following assumptions: 
\begin{enumerate}[itemsep=1.5pt,
label=\textnormal{(G\arabic*)},
ref=\textnormal{(G\arabic*)}
]
\item
\label{ass:metric-symmetry}
For every $\bfu \in \bbSM_{\regs}$, $\calG_{\bfu}$ is symmetric, i.e., $\langle\calG_{\bfu}\bfv,\bfw\rangle = \langle\calG_{\bfu}\bfw,\bfv\rangle$ for all $\bfv,\bfw\in\bfHonezeroD$.

\item
\label{ass:metric-bounded-coercive}
For every $\bfu\in\bbSM_{\regs}$, $\calG_{\bfu}$ is coercive and bounded, i.e., there exist $c_{\bfu},C_{\bfu}>0$ such that
\[ 
c_{\bfu}\|\bfv\|_{\bfHonezero}^{2}
\leq
\langle\calG_{\bfu}\bfv,\bfv\rangle,
\qquad
\bigl|\langle\calG_{\bfu}\bfv,\bfw\rangle\bigr|
\leq
C_{\bfu}\|\bfv\|_{\bfHonezero}\|\bfw\|_{\bfHonezero}
 \quad \mbox{for all} \, \, \bfv,\bfw\in\bfHonezeroD.\] 
 
\item
\label{ass:metric-dependence}
The map $\bfu \mapsto \calG_{\bfu}$ is smooth from $\bbSM_{\regs}$ into the space of bounded linear operators from $\bfHonezeroD$ into $\bfHminusoneD$. \end{enumerate}
By~Assumptions~\ref{ass:metric-symmetry} and \ref{ass:metric-bounded-coercive}, 
\begin{align}
(\bfv,\bfw)_{\calG_{\bfu}}
:=
\langle\calG_{\bfu}\bfv,\bfw\rangle,
\qquad
\bfv,\bfw\in\bfHonezeroD,
\label{eq:ambient-G-inner-product}
\end{align}
defines an inner product on $\bfHonezeroD$. The induced norm
$\|\bfv\|_{\calG_{\bfu}} := \sqrt{(\bfv,\bfv)_{\calG_{\bfu}}}$ 
is equivalent to the standard norm $\| \bfv\|_{\bfHonezero}$, and $\calG_{\bfu}:\bfHonezeroD\rightarrow\bfHminusoneD$ is an isomorphism by the Lax--Milgram theorem. 
By restricting the inner product \eqref{eq:ambient-G-inner-product} to the
tangent spaces $\Tan_\bfu\bbSM$, we obtain a~strong Riemannian metric on
$\bbSM_{\regs}$, which depends smoothly on the base point by Assumption~\ref{ass:metric-dependence}. 

The \emph{ambient gradient} $\nabla_{\calG_\bfu}E(\bfu)\in\bfHonezeroD$ is the unique element such that 
\begin{equation}
\bigl(
\nabla_{\calG_{\bfu}}E(\bfu),\bfw
\bigr)_{\calG_{\bfu}}
=
\langle E'(\bfu),\bfw\rangle
\qquad
\text{for all }\bfw\in\bfHonezeroD.
\label{eq:def-ambient-G-gradient}
\end{equation}
Its existence follows from the Riesz representation theorem under Assumptions~\ref{ass:metric-symmetry} and~\ref{ass:metric-bounded-coercive}, and it is given explicitly by $\nabla_{\calG_{\bfu}}E(\bfu) =
\calG_{\bfu}^{-1}E'(\bfu)$. Computationally, $\calG_\bfu$ thus plays the role of 
a~state-dependent preconditioner~\cite{FengTang2025}, since the ambient gradient is obtained by applying $\calG_\bfu^{-1}$ to the derivative of the energy. In general, the ambient gradient does not belong to the tangent space~$\Tan_\bfu\bbSM$ and therefore cannot be used directly as a~search direction. Instead, we use the \emph{Riemannian gradient} defined as the unique element 
$\grad_{\calG_{\bfu}}E(\bfu) \in \Tan_{\bfu}\bbSM$ that satisfies 
\begin{equation}
\bigl(
\grad_{\calG_{\bfu}}E(\bfu),\bfxi
\bigr)_{\calG_{\bfu}}
=
\langle E'(\bfu),\bfxi\rangle
\qquad
\text{for all }
\bfxi\in\Tan_{\bfu}\bbSM.
\label{eq:def-riemannian-G-gradient}
\end{equation}
It can be obtained by projecting the ambient gradient orthogonally onto~$\Tan_{\bfu}\bbSM$ with respect to the metric~$(\cdot,\cdot)_{\calG_{\bfu}}$.
For this, let $\Pi_\bfu^{\calG_\bfu}:\bfHonezeroD\to\Tan_\bfu\bbSM$ denote the $\calG_\bfu$-orthogonal projection given by  
\begin{equation}\label{eq:projection}
\bigl(\Pi_\bfu^{\calG_\bfu}\bfv,\bfxi\bigr)_{\calG_\bfu}=(\bfv,\bfxi)_{\calG_\bfu}
\qquad\text{for all }\bfxi\in\Tan_\bfu\bbSM,\ \bfv\in\bfHonezeroD,
\end{equation}
It is well-defined since $\Tan_\bfu\bbSM$ is a~closed subspace of $\bigl(\bfHonezeroD,(\cdot,\cdot)_{\calG_\bfu}\bigr)$. 
Using \eqref{eq:def-ambient-G-gradient} and \eqref{eq:projection}, we obtain that
$\langle E'(\bfu),\bfxi\rangle
  = \bigl(\Pi_{\bfu}^{\calG_{\bfu}}( \nabla_{\calG_{\bfu}}E(\bfu)),\bfxi \bigr)_{\calG_{\bfu}}$ for all $\bfxi\in\Tan_{\bfu}\bbSM$.
Then the Riemannian gradient is represented as
\begin{equation}
\grad_{\calG_{\bfu}}E(\bfu)
=
\Pi_{\bfu}^{\calG_{\bfu}}
\bigl( \nabla_{\calG_{\bfu}}E(\bfu) \bigr).
\label{eq:def-riemannian-gradient}
\end{equation}
Choosing
$\bfxi=-\grad_{\calG_{\bfu}}E(\bfu)$
in \eqref{eq:def-riemannian-G-gradient} immediately yields
\begin{align}
\langle
E'(\bfu),
-\grad_{\calG_{\bfu}}E(\bfu)
\rangle
=
-
\bigl\|
\grad_{\calG_{\bfu}}E(\bfu)
\bigr\|_{\calG_{\bfu}}^{2}
\leq 0.
\label{eq:G-gradient-descent}
\end{align}
Hence, unless
$\grad_{\calG_{\bfu}}E(\bfu)=\bfzero_\bfu$,
the negative Riemannian gradient is the direction of maximal decrease of the constraint energy with respect to the metric $(\cdot,\cdot)_{\calG_{\bfu}}$.

%
\subsection{Metric-dependent orthogonal projection}
\label{subsec:metric-dependent-projection}

The Riemannian gradient~\eqref{eq:def-riemannian-gradient} requires the $\calG_\bfu$-orthogonal projection onto $\Tan_\bfu\bbSM$. Since~the tangent space $\Tan_\bfu\bbSM$ has codimension two, this projection admits an~explicit representation, which generalizes the Euclidean construction in \cite[Lemma~4.1]{TiCaWuWe20}.

\begin{proposition}[$\calG_\bfu$-orthogonal projection]
\label{prop:metric-projection}
Let $\bfu\in\bbSM_{\regs}$ and let
$\bfv\in\bfHonezeroD$. Then the
$\calG_{\bfu}$-orthogonal projection of $\bfv$ onto
$\Tan_{\bfu}\bbSM$ is given by
\begin{align}
\Pi_{\bfu}^{\calG_{\bfu}}\bfv
= \bfv - \alpha_{\bfu}(\bfv)\, \calG_{\bfu}^{-1}\calI\bfu
- \beta_{\bfu}(\bfv)\, \calG_{\bfu}^{-1}\calI(\bfu\bfGamma),
\label{eq:metric-projection-representation}
\end{align}
where
$\bigl[\alpha_{\bfu}(\bfv),\beta_{\bfu}(\bfv)\bigr]^T\in\R^2$
is the unique solution to the linear system
\begin{align}
\begin{bmatrix}
(\bfu,\calG_{\bfu}^{-1}\calI\bfu)_{\bfLtwo}
&
(\bfu,\calG_{\bfu}^{-1}\calI(\bfu\bfGamma))_{\bfLtwo}
\\[0.2em]
(\bfu\bfGamma,\calG_{\bfu}^{-1}\calI\bfu)_{\bfLtwo}
&
(\bfu\bfGamma,\calG_{\bfu}^{-1}\calI(\bfu\bfGamma))_{\bfLtwo}
\end{bmatrix}
\begin{bmatrix}
\alpha_{\bfu}(\bfv)\\[0.2em]
\beta_{\bfu}(\bfv)
\end{bmatrix}
=
\begin{bmatrix}
(\bfu,\bfv)_{\bfLtwo}\\[0.2em]
(\bfu\bfGamma,\bfv)_{\bfLtwo}
\end{bmatrix}.
\label{eq:projection-linear-system}
\end{align}
\end{proposition}

\begin{proof}
We first show that the $\calG_{\bfu}$-orthogonal complement of $\Tan_{\bfu}\bbSM$ in $\bfHonezeroD$ is given by the $\calG_\bfu$-normal space
\begin{align}
\Nor_{\bfu}^{\calG_{\bfu}}\bbSM
:= \bigl(\Tan_{\bfu}\bbSM\bigr)^{\perp_{\calG_{\bfu}}}
= \Span\left\{
\calG_{\bfu}^{-1}\calI\bfu,\,
\calG_{\bfu}^{-1}\calI(\bfu\bfGamma)
\right\}.
\label{eq:metric-normal-space}
\end{align}
Indeed, for every $\bfxi\in\Tan_{\bfu}\bbSM$, we have
\begin{align*}
\bigl(\calG_{\bfu}^{-1}\calI\bfu,\bfxi\bigr)_{\calG_{\bfu}}
&= \langle\calI\bfu,\bfxi\rangle
= (\bfu,\bfxi)_{\bfLtwo}
= 0,\\
\bigl(\calG_{\bfu}^{-1}\calI(\bfu\bfGamma),\bfxi\bigr)_{\calG_{\bfu}}
&= \langle\calI(\bfu\bfGamma),\bfxi\rangle
= (\bfu\bfGamma,\bfxi)_{\bfLtwo}
= 0,
\end{align*}
and hence both $\calG_{\bfu}^{-1}\calI\bfu$ and $\calG_{\bfu}^{-1}\calI(\bfu\bfGamma)$ belong to $(\Tan_{\bfu}\bbSM)^{\perp_{\calG_{\bfu}}}$. They are linearly independent, since $\calG_\bfu^{-1}$ and~$\calI$ are injective, and $\bfu$ and $\bfu\bfGamma$ are linearly independent by regularity. Finally, since $\bfu\in\bbSM_{\regs}$, $\Tan_{\bfu}\bbSM$ is a~closed subspace of codimension two, so its orthogonal complement is two-dimensional, which proves~\eqref{eq:metric-normal-space}.

Consequently, by the orthogonal decomposition $\bfHonezeroD=\Tan_\bfu\bbSM\oplus\Nor_\bfu^{\calG_\bfu}\bbSM$, every $\bfv\in\bfHonezeroD$ can be uniquely written as $\bfv = \Pi_{\bfu}^{\calG_{\bfu}}\bfv
+ \alpha_{\bfu}(\bfv)\, \calG_{\bfu}^{-1}\calI\bfu
+ \beta_{\bfu}(\bfv)\, \calG_{\bfu}^{-1}\calI(\bfu\bfGamma).$ Testing with $\bfu$ and~$\bfu\bfGamma$ in~$\bfLtwo$ and using $\Pi_\bfu^{\calG_\bfu}\bfv\in\Tan_\bfu\bbSM$ yields the linear system~\eqref{eq:projection-linear-system}. Its coefficient matrix is the $\calG_\bfu$-Gram matrix of the linearly independent vectors $\calG_{\bfu}^{-1}\calI\bfu$ and  $\calG_{\bfu}^{-1}\calI(\bfu\bfGamma) $ and is therefore symmetric positive definite. Thus, the coefficients
$\alpha_{\bfu}(\bfv)$ and $\beta_{\bfu}(\bfv)$ are uniquely determined.
\end{proof}

Taking $\bfv=\nabla_{\calG_\bfu}E(\bfu)$ in~\eqref{eq:metric-projection-representation} gives the following representation for the Riemannian gradient.

\begin{corollary}[Representation of the Riemannian gradient]
\label{cor:riemannian-gradient-representation}
Let $\bfu\in\bbSM_{\regs}$. Then
\[ 
\grad_{\calG_{\bfu}}E(\bfu)
= \nabla_{\calG_{\bfu}}E(\bfu) - \alpha_{\bfu}\,\calG_{\bfu}^{-1}\calI\bfu
- \beta_{\bfu}\,\calG_{\bfu}^{-1}\calI(\bfu\bfGamma),
\] 
where
\begin{align}
\label{def-alpha-u}
\alpha_{\bfu} &=
\frac{ (\bfu\bfGamma,\calG_{\bfu}^{-1}\calI(\bfu\bfGamma))_{\bfLtwo}\,
(\bfu,\nabla_{\calG_{\bfu}}E(\bfu))_{\bfLtwo} -
(\bfu,\calG_{\bfu}^{-1}\calI(\bfu\bfGamma))_{\bfLtwo}\,
(\bfu\bfGamma,\nabla_{\calG_{\bfu}}E(\bfu))_{\bfLtwo}
}
{(\bfu,\calG_{\bfu}^{-1}\calI\bfu)_{\bfLtwo}\,
(\bfu\bfGamma,\calG_{\bfu}^{-1}\calI(\bfu\bfGamma))_{\bfLtwo}
- (\bfu,\calG_{\bfu}^{-1}\calI(\bfu\bfGamma))_{\bfLtwo}^{2}},\\[2mm]
\label{def-beta-u}\beta_{\bfu} &=
\frac{
(\bfu,\calG_{\bfu}^{-1}\calI\bfu)_{\bfLtwo}\,
(\bfu\bfGamma,\nabla_{\calG_{\bfu}}E(\bfu))_{\bfLtwo}
-
(\bfu,\calG_{\bfu}^{-1}\calI(\bfu\bfGamma))_{\bfLtwo}\,
(\bfu,\nabla_{\calG_{\bfu}}E(\bfu))_{\bfLtwo}
}
{(\bfu,\calG_{\bfu}^{-1}\calI\bfu)_{\bfLtwo}\,
(\bfu\bfGamma,\calG_{\bfu}^{-1}\calI(\bfu\bfGamma))_{\bfLtwo}
- (\bfu,\calG_{\bfu}^{-1}\calI(\bfu\bfGamma))_{\bfLtwo}^{2}}.
\end{align}
\end{corollary}

Thus, the computation of $\grad_{\calG_{\bfu}}E(\bfu)$ reduces to evaluating $\nabla_{\calG_{\bfu}}E(\bfu)=\calG_{\bfu}^{-1}E'(\bfu)$, applying the same operator $\calG_{\bfu}^{-1}$ to $\calI\bfu$ and $\calI(\bfu\bfGamma)$, and 
calculating $\alpha_{\bfu}$ and $\beta_{\bfu}$ as in~\eqref{def-alpha-u} and~\eqref{def-beta-u}, respectively.

\begin{remark}[Normal spaces and retractions]
The $\bfLtwo$-normal space $\Nor_\bfu\bbSM=\Span\{\bfu,\bfu\bfGamma\}$, used for the construction of the retraction in Section~\textup{\ref{sec:retraction}}, is determined by the constraints alone, whereas the \mbox{$\calG_\bfu$-nor}\-mal space $\Nor_\bfu^{\calG_\bfu}\bbSM=\Span\{\calG_{\bfu}^{-1}\calI\bfu,\, \calG_{\bfu}^{-1}\calI(\bfu\bfGamma)\}$, used by the projection~$\Pi_\bfu^{\calG_\bfu}$, depends on~$\calG_\bfu$. The retraction could equally be constructed by correcting the tangent step with a~$\calG_\bfu$-normal displacement that enforces the mass and magnetization constraints. For first-order methods, this choice is of minor importance, since any two retractions  differ only by terms of second order in the step. For second-order methods, however, the interplay between retraction and metric becomes more significant, and a~metric-adapted retraction may then be preferable. 
\end{remark}

%
\subsection{Abstract Riemannian gradient descent method}
\label{subsec:abstract-riemannian-gradient-method}

Combining the metric, the orthogonal projection, and the retraction developed in the previous subsections naturally leads to a~RGD method on the regular part $\,\bbSM_{\regs}$. The method is summarized in Algorithm~\ref{alg:riemannian-gradient}.

\begin{algorithm}[h!]
\caption{Riemannian gradient descent method}
\label{alg:riemannian-gradient}
\begin{algorithmic}
\Require Metric operator $\calG_\bfu$ on $\,\bbSM_{\regs}$, retraction $R_{\bfu}$, initial guess $\bfu^0\in\bbSM_{\regs}$.
\For{$n=0,1,\dots$}
  \State Compute $\nabla_{\calG_{\bfu^n}}E(\bfu^n)=\calG_{\bfu^n}^{-1}E'(\bfu^n)$, $\bfn_{\bfu^n}=\calG_{\bfu^n}^{-1}\calI\bfu^n$, and $\bfm_{\bfu^n}=\calG_{\bfu^n}^{-1}\calI(\bfu^n\bfGamma)$.
  \State Compute $\alpha_{\bfu^n}$ and $\beta_{\bfu^n}$ given in \eqref{def-alpha-u} and \eqref{def-beta-u}, respectively.
  \State Compute a~search direction $\bfd^n=-\nabla_{\calG_{\bfu^n}}E(\bfu^n)+\alpha_{\bfu^n}\bfn_{\bfu^n}+\beta_{\bfu^n}\bfm_{\bfu^n}$.
  \State Compute a~step size $\tau_n>0$. 
  \State Update $\bfu^{n+1}=R_{\bfu^n}(\tau_n\bfd^n)$.
\EndFor
\end{algorithmic}
\end{algorithm}

Each iteration requires three solves with the same operator $\calG_{\bfu^n}$, a~$2\times2$ linear system for the projection coefficients $\alpha_{\bfu^n}$ and $\beta_{\bfu^n}$, and a~$2\times2$ nonlinear system for the retraction~$R_{\bfu^n}$. By~\eqref{eq:G-gradient-descent}, $\bfd^n$ is a~descent direction unless $\grad_{\calG_{\bfu^n}}E(\bfu^n)=\bfzero_{\bfu^n}$. This abstract algorithm separates the three
essential ingredients of the proposed optimization framework:
the metric operator~$\calG_\bfu$ determines the notion of steepest descent, the (metric-dependent) projection $\Pi_\bfu^{\calG_\bfu}$ enforces tangency, and the retraction $R_\bfu$ restores feasibility. Different metric operators thus give rise to different
descent directions and orthogonal projections, while sharing the same tangent spaces and retraction.

The following theorem establishes the convergence of the RGD method for non-integer magnetizations under an~additional energy decrease  assumption. Its first statement is a~direct consequence of \cite[Corollary~6.15]{ZalPS26}, and the second follows from standard compactness arguments.

\begin{theorem}\label{theo:limit-Riemannian-gradient}
Let $M\notin\{-F,\dots,F\}$ and let $\,\bbSM$ be endowed with a~Riemannian metric satisfying Assumptions~\ref{ass:metric-symmetry}--\ref{ass:metric-dependence}, where the constants in~\ref{ass:metric-bounded-coercive} are uniform on bounded subsets of~$\bfHonezeroD$. Assume that $\{\bfu^n\}_{n\ge0}$ generated by Algorithm~\ref{alg:riemannian-gradient} satisfies the energy decay condition
\[
E(\bfu^n)-E(\bfu^{n+1})\ge c\,\|\grad_{\calG_{\bfu^n}}E(\bfu^n)\|_{\calG_{\bfu^n}}^2
\qquad\text{for all } n\ge0
\]
with some constant $c>0$. Then the following statements hold.
\begin{enumerate}[label=\textup{(\roman*)}]
\item $\lim\limits_{n\to\infty}\|\grad_{\calG_{\bfu^n}}E(\bfu^n)\|_{\calG_{\bfu^n}}=0$.
\item There exists a~subsequence of $\{\bfu^n\}_{n\geq 0}$ that converges strongly in $\bfHonezeroD$ to a~constrained critical point $\bfu_\star\in\bbSM$ of $E$, i.e., there exist $\lambda_\star,\mu_\star\in\R$ such that $(\bfu_\star,\lambda_\star,\mu_\star)$ solves~\eqref{eq:nlevp}. 
\end{enumerate}
\end{theorem}

Whether the energy decrease property holds depends on the particular choice of the Riemannian metric, the retraction, and the step-size strategy. Deriving sufficient conditions for specific choices of these ingredients, proving the convergence of the entire sequence, and extending the analysis to integer magnetizations are beyond the scope of this paper and are left for further research.   

%
\subsection{Examples of metric operators}
\label{subsec:examples-metric-operators}
The abstract framework developed in the previous subsections applies to
any family of metric operators satisfying
Assumptions~\ref{ass:metric-symmetry}--\ref{ass:metric-dependence}.  While any admissible metric produces the same set of constrained critical points, different metrics induce different search directions and therefore lead to different convergence
behavior. Following the energy-adaptive approach for single-component BECs \cite{AHYY26,APS22,HeP20,HeYa25} and its multicomponent extensions \cite{AltHPS26,HerSY25}, we construct~$\calG_\bfu$ from the first variation of the energy functional~$E$ by freezing (parts of) the nonlinear coefficients at the current state. Differentiating~\eqref{eq:reduced-spin-F-energy} in direction $\bfw\in\bfHonezeroD$ yields
\begin{align}
\langle E'(\bfu),\bfw\rangle
&= \Re \int_\D 
\nabla\bfu:\nabla\overline{\bfw} \,\dx
+ 2\, \Re\int_\D\!\bfu(V \bfI + q\bfGamma^2)\cdot\overline{\bfw}
\,\dx \nonumber\\
&\qquad
+ 2\, \beta_0\,\Re
\int_\D
\rho(\bfu)\,
\bfu\cdot\overline{\bfw}\dx
+
\int_\D
\rmD W_{\spin}^{(F)}(\bfu)[\bfw]\,\dx ,
\label{eq:energy-first-variation}
\end{align}
Hence, the derivative naturally decomposes into a linear differential
operator, a cubic density contribution, and the derivative of the
spin-dependent interaction. In particular,
for spin-$F$ condensates with $F=1,2,3$, considered in Section~\ref{subsec:spin-F-energy}, the latter is given by 
\begin{align*}
& \int_\D\rmD W_{\spin}^{(F)}(\bfu)[\bfw]\,\dx
= 2\,\beta_1\,\Re\int_\D\sum_{k=-1}^{1}(\bfu\bfS_{1,k}^F\cdot\overline{\bfu})\,(\bfu\bfS_{1,k}^F\cdot\overline{\bfw})\,\dx\notag\\
& \qquad +2\,\beta_2\,\Re\int_\D(\bfu\bfS_{2}^F\cdot\bfu)\,(\overline{\bfu}\bfS_{2}^F\cdot\overline{\bfw})\,\dx 
+2\,\beta_3\,\Re\int_\D\sum_{k=-2}^{2}(\bfu\bfS_{3,k}\cdot\bfu)\,(\overline{\bfu}\bfS_{3,k}\cdot\overline{\bfw})\,\dx .\notag
\end{align*}
The metrics below differ in how much information from~\eqref{eq:energy-first-variation} they incorporate. Most of them act componentwise and are therefore \emph{right-equivariant}, i.e., $\calG_\bfu(\bfv\bfD)=(\calG_\bfu\bfv)\bfD$ for all real diagonal matrices $\bfD$. In this case, $\mathbf \calG_\bfu^{-1}\bigl((\calI\bfu)\bfGamma\bigr)=(\calG^{-1}_{\bfu} \calI \bfu)\bfGamma$, so that the search direction in Algorithm~\ref{alg:riemannian-gradient} becomes
\[
\bfd^n=-\calG^{-1}_{\bfu^n}E^\prime(\bfu^n)+\mathbf \calG^{-1}_{\bfu^n} \calI \bfu^n\bigl(\alpha_{\bfu^n}\bfI+\beta_{\bfu^n}\bfGamma\bigr),
\]
which requires only two linear solves with $\calG_{\bfu^n}$.

In the following, we discuss possible choices of the Riemannian metric on $\,\bbSM$ and the resulting RGD schemes. 

%
\subsubsection{\texorpdfstring{$\bfLtwo$-metric}{L2-metric}}
\label{sssec:L2-metric}
The simplest choice is the $\bfLtwo$-metric induced by the inner product~\eqref{eq:L2_inner_product}, with the metric operator~$\calG=\calI$. Then the corresponding ambient gradient would be the $\bfLtwo$-Riesz representative of $E'(\bfu)$, which exists only if $E'(\bfu)$ lies in the range of $\calI$, i.e., under additional regularity assumptions. The $\bfLtwo$-metric is therefore naturally viewed as a weak Riemannian metric in the infinite-dimensional setting. For a~discussion of weak Riemannian metrics and the associated difficulties in the optimization context, we refer to~\cite{ZalPS26} and the references therein. As the $\bfLtwo$-metric violates Assumption~\ref{ass:metric-bounded-coercive}, it lies outside the present framework.

After spatial discretization, all norms on the resulting finite-dimensional space are equivalent. Consequently, the discrete $\bfLtwo$-gradient is well-defined and can be used in practice. This viewpoint underlies, for example, the normalized Sobolev gradient flow methods in \cite{WuLiuCai2025}, where the $\bfLtwo$-metric serves as one of the reference choices for comparison with Sobolev metrics. In a~classical fully discrete RGD method, the $\bfLtwo$-gradient suffers from severe restrictions on the step size~$\tau_n$, reflecting the stiffness of the elliptic part of the energy. In the context of normalized gradient flows, this difficulty can be avoided by discretizing the underlying $\bfLtwo$-gradient flow with an implicit time stepping scheme, cf. \cite{HeJa25}.

%
\subsubsection{\texorpdfstring{$\bfH_0^1$-metric}{H10-metric}}
\label{sssec:H10-metric}
A classical choice is the $\bfHonezero$-metric induced by the inner product \eqref{eq:H10_inner_product}, i.e., 
\[
(\bfv,\bfw)_{\bfHonezero} = \Re\int_\D \nabla\bfv:\nabla\overline{\bfw}\,\dx = \langle\calG^{\bm{H}^1_0} \bfv,\bfw\rangle
\]
with the negative weak vector Laplace operator $\calG^{\bm{H}^1_0} \bfv = -\boldsymbol{\Delta}\bfv := (-\Delta v_F,\ldots,-\Delta v_{-F})$ subject
to homogeneous Dirichlet boundary conditions. It satisfies Assumptions~\ref{ass:metric-symmetry}--\ref{ass:metric-dependence} and is right-equivariant, so each RGD step requires two vector Poisson solves. Compared with the \mbox{$\bfLtwo$-metric}, it incorporates the elliptic part of the energy and therefore yields substantially better scaled search directions, cf. \cite{CLLZ24}. Following~\cite{DaK10}, it can be shifted to account for the potential and quadratic Zeeman term, yielding the metric operator
\[
\calG^{V,q}\bfv 
= -\boldsymbol{\Delta} \bfv +2\,\calI\bfv\big(V\bfI+q\bfGamma^2) 
+ c^{V,q}\,\calI\bfv,
\]
where $c^{V,q}\geq 2\,\max\{0,-q\}F^2$ ensures coercivity and thus Assumption~\ref{ass:metric-bounded-coercive}. Although the induced norm is equivalent to the $\bfHonezero$-norm, the equivalence constants depend on~$q$, so the additional terms can improve the performance, especially for large $|q|$.

%
\subsubsection{Density-adaptive metric}
\label{sssec:Density-adaptive-metric}
A natural state-dependent metric is obtained by freezing the density in~\eqref{eq:energy-first-variation} at the current state and dropping the spin interaction term. This leads to the weak bilinear form
\[
(\bfv,\bfw)_{\Gdensity{\bfu}}
=
 \Re\int_\D \nabla\bfv:\nabla\overline{\bfw}\,\dx
+ 2\,\Re\int_\D \bfv(V \bfI+q\bfGamma^2)\cdot\overline{\bfw}\,\dx
+ 2\,\beta_0\, \Re\int_\D \rho(\bfu)\, \bfv\cdot\overline{\bfw}\,\dx.
\]
The associated metric operator $\Gdensity{\bfu}:\bfHonezeroD\rightarrow \bfHminusoneD$ is therefore given by
\[
\Gdensity{\bfu}\bfv=-\boldsymbol\Delta\bfv+2\,\calI\bfv\bigl(V\bfI+q\bfGamma^2\bigr)+2\,\beta_0\,\rho(\bfu)\,\calI\bfv,
\]
For $q\ge0$ and $\beta_0\ge0$, this operator is coercive; otherwise, a shift $c_\bfu^{\mathrm{dens}}\calI$ with
\[
c_\bfu^{\mathrm{dens}}\ge2\max\{0,-q\}F^2+\tfrac12\bigl(\max\{0,-\beta_0\}\bigr)^4(2F+1)^4C_6^6\|\bfu\|_{\bfLfour}^8
\]
ensures Assumption~\ref{ass:metric-bounded-coercive}; see the proof of \cite[Proposition~1]{AltHPS26}. The operator $\Gdensity{\bfu}$ acts componentwise and is hence right-equivariant, so each RGD step requires two solves, each consisting of $2F+1$ scalar Schr\"odinger-type problems. Compared with $\calG^{V,q}$, the metric operator $\Gdensity{\bfu}$ adapts to the current state and captures important local scaling information of the energy functional.

%
\subsubsection{Diagonal spin-adaptive metric}
\label{sssec:diag-spin-metric}
The density-adaptive metric neglects the spin-dependent part of the derivative~$E'(\bfu)$. It can be refined by incorporating suitable contributions of the spin interaction into the metric operator. In general, we write such a metric operator in the form
\mbox{$\calG_{\bfu}^{\mathrm{spin}} = \calG_{\bfu}^{\mathrm{dens}} + \calS_{\bfu}$},
where~$\calS_{\bfu}$ represents a symmetric approximation of the local spin-dependent contribution $\rmD W_{\spin}^{(F)}(\bfu)$. The precise form of $\calS_{\bfu}$ depends on the underlying spin model and has to be chosen such that~$\calG_{\bfu}^{\mathrm{spin}}$ satisfies
Assumptions~\ref{ass:metric-symmetry}--\ref{ass:metric-dependence}. A~natural choice is obtained by retaining the dominant symmetric part of $\rmD W_{\spin}^{(F)}(\bfu)$ while discarding terms that would destroy coercivity or lead to unnecessarily expensive linear solves. 

Since $W_{\spin}^{(F)}(\bfu)$ is homogeneous of degree four by Assumption~\ref{ass:spin-density}, its derivative can be represented as $\rmD W_{\spin}^{(F)}(\bfu)= 2\,\bfu\bfD_{\bfu} + \bfr_{\bfu}$, 
where $\bfD_{\bfu} = \diag \bigl( d_F(\bfu),\ldots, d_{-F}(\bfu) \bigr)$ has diagonal entries $d_j(\bfu)$ given by homogeneous quadratic polynomials, and $\bfr_{\bfu}=\big(r_F(\bfu),\ldots,r_{-F}(\bfu)\big)$ with each component $r_j(\bfu)$ being a~homogeneous cubic polynomial, where $u_j$ does not appear as a~factor. 
For example, for a~spin-$1$ condensate introduced in Section~\textup{\ref{subsec:spin-F-energy}}, the derivative of the spin-dependent density $W_{\textrm{\spin}}^{(1)}(\bfu) = \frac{\beta_1}{2}|\bfF(\bfu)|^2$ takes the form $\rmD W_{\textrm{\spin}}^{(1)}(\bfu) = 2 \bfu\bfD_{\bfu}+\bfr_{\bfu}$, where 
\mbox{$\bfD_{\bfu}=\diag\big(d_1(\bfu),d_0(\bfu),d_{-1}(\bfu)\big)$} and $\bfr_{\bfu}=\big(r_1(\bfu), r_0(\bfu), r_{-1}(\bfu)\big)$ with 
\begin{align*}
d_1(\bfu)\;
& = \beta_1 \bigl( |u_0|^2\!+\!|u_1|^2\!-\!|u_{-1}|^2 \bigr),
& \quad r_1(\bfu)\; & = 2\beta_1u_0^2\,\overline{u}_{-1},\\
d_0(\bfu)\; & = \beta_1 \bigl( |u_1|^2\!+\textbf{}|u_{-1}|^2 \bigr),
& \quad r_0(\bfu)\; & = 4\beta_1u_1\,u_{-1}\,\overline{u}_0,\\
d_{-1}(\bfu) & = \beta_1 \bigl( |u_0|^2\!+\!|u_{-1}|^2\!-\!|u_1|^2 \bigr),
& \quad r_{-1}(\bfu) & = 2\beta_1u_0^2\,\overline{u}_1.
\end{align*} 
For spin-$2$ and spin-$3$ condensates, the diagonal entries of $\bfD_{\bfu}$ can be found in~\cite[Appendix~A]{WuLiuCai2025}. \!\!

By incorporating the diagonal contribution $\bfD_{\bfu}$ into the metric while disregarding the remaining term $\bfr_{\bfu}$, we define the diagonal spin-adaptive metric operator \mbox{$\calG_{\bfu}^{\mathrm{dspin}}:\bfHonezeroD\rightarrow\bfHminusoneD$}~as
\[
\calG_{\bfu}^{\mathrm{dspin}}\,\bfv
= -\boldsymbol{\Delta}\bfv 
+ 2\,\calI\bfv(V\bfI + q\,\bfGamma^2) 
+ 2\,\beta_0\rho(\bfu)\calI\bfv 
+ 2\,\calI\bfv\bfD_{\bfu}.
\]
Using the diagonal structure of $V\bfI + q\,\bfGamma^2$ and $\bfD_{\bfu}$, the action of $\calG_{\bfu}^{\mathrm{dspin}}$ can be expressed componentwise as
$\calG_{\bfu}^{\mathrm{dspin}}\,\bfv = \big(\calG_{\bfu,F}^{\mathrm{dspin}}\,v_F,\ldots, \calG_{\bfu,-F}^{\mathrm{dspin}}\,v_{-F}\big)$
with the component operators 
\[
\calG_{\bfu,j}^{\mathrm{dspin}}\,v_j=-\Delta v_j + 2\,\big( V+q\,j^2+\beta_0\rho(\bfu)+d_j(\bfu) \big)v_j, \qquad j=-F,\ldots,F.
\]
Hence, despite incorporating information from the spin interaction, this particular realization remains acting componentwise, and the evaluation of the associated Riemannian gradient requires only two sets of $2F+1$ scalar elliptic solves involving the same component operators. 
If necessary, these operators can be shifted 
to ensure that Assumption~\ref{ass:metric-bounded-coercive} holds. 

The diagonal spin approximation preserves the computational advantage of fully decoupled scalar elliptic solves while incorporating additional local information from the spin interaction. As a~result, the resulting metric can be applied componentwise and retains much of the simplicity of the density-adaptive metric. This makes it an attractive compromise between computational efficiency and the ability to capture spin-dependent effects.

%
\subsubsection{Full spin-adaptive metric} 
The diagonal spin-adaptive metric from the previous subsection incorporates only the componentwise density contributions of the spin interaction. A more accurate approximation is obtained by retaining the full frozen spin Hamiltonian. In particular, for spin-$F$ condensates with $F=1,2,3$, this leads to the full spin-adaptive metric  operator
\begin{align*}
\calG_{\bfu}^{\mathrm{spin}} \bfv
& = -\boldsymbol{\Delta}\bfv 
+ 2\,\calI\bfv(V\bfI + q\bfGamma^2) 
+ 2\,\beta_0\,\rho(\bfu)\,\calI\bfv \\
& \quad + 2\,\beta_1 \sum_{k=-1}^{1} (\bfu \bfS_{1,k}^{F}\bfu^*) \,\calI\bfv\bfS_{1,k}^{F}
+ 2\,\beta_2\, (\bfu \bfS_{2}^{F}\bfu^T) \,\calI\overline{\bfv}\bfS_{2}^{F}
+ 2\,\beta_3 \sum_{k=-2}^{2} (\bfu \bfS_{3,k}\bfu^T) \,\calI\overline{\bfv}\bfS_{3,k}.
\end{align*}
Since the frozen spin interaction is, in general, an indefinite matrix-valued potential, the coercivity of $\calG_{\bfu}^{\mathrm{spin}}$ requires separate verification. If necessary, a~shift $c_{\bfu}\calI$ with sufficiently large positive~$c_\bfu$ may be added to this operator. Furthermore, taking into account that $E'(\bfu)=\calG_{\bfu}^{\mathrm{spin}}\bfu$, we obtain a~particularly simple expression for the ambient gradient \mbox{$\nabla_{\calG_{\bfu}^{\mathrm{spin}}}E(\bfu)= \bfu$}.

In contrast to the diagonal spin-adaptive metric operator $\calG_{\bfu}^{\mathrm{dspin}}$, the spin matrices $\bfS_{1,k}^{F}$, $\bfS_{2}^{F}$, and~$\bfS_{3,k}$ couple the components, so $\calG_{\bfu}^{\mathrm{spin}}$ is neither componentwise nor right-equivariant. Each RGD step therefore requires two coupled vector-valued solves, for $\bigl(\calG_{\bfu}^{\mathrm{spin}}\bigr)^{-1} (\calI \bfu)$ and $\bigl(\calG_{\bfu}^{\mathrm{spin}}\bigr)^{-1}\calI(\bfu \bfGamma)$, while the ambient gradient comes for free. The resulting search direction accounts for the coupling between the spin components, at the price of coupled instead of decoupled scalar problems. 

Note that the same computational simplification for the Riemannian gradient remains valid if a shift $c_\bfu^{\mathrm{spin}}\calI$ is introduced to ensure coercivity. In this case, the ambient gradient is instead given by $\nabla_{\calG_{\bfu}^{\mathrm{spin}}+c_{\bfu}^{\mathrm{spin}}\calI} E(\bfu) = \bfu-c_{\bfu}^{\mathrm{spin}}(\calG_{\bfu}^{\mathrm{spin}}+c_{\bfu}^{\mathrm{spin}}\calI)^{-1}\calI\bfu$. However, since the correction belongs to the metric-dependent normal space, it vanishes under the orthogonal projection onto the tangent space. Hence, also for the shifted operator, the Riemannian gradient is obtained by projecting~$\bfu$ onto $\Tan_{\bfu}\bbSM$ with respect to the chosen metric.


\section{Numerical experiments}
\label{sec:numerical_experiments}

In this section, we illustrate the performance of the RGD method (Algorithm~\ref{alg:riemannian-gradient}) for spin-$1$ and spin-$2$ condensates. We investigate the influence of the metric on the convergence behavior of the method, compare the $\bfLtwo$-normal retraction from Section~\ref{sec:retraction} with existing retractions, and evaluate the performance of several step-size strategies. The numerical experiments aim to compare the performance of these choices.
The implementation was done in the Julia programming language using standard packages. All numerical experiments were conducted on a~Macbook Air equipped with an~M4 processor, using eight threads. The source code used to generate the results is available in the GitHub repository \vspace*{-1mm}
\begin{center}
\url{http://www.github.com/laurahuynh97/riemannian-spinor-becs}.
\end{center}

We consider the spin-$1$ and spin-$2$ models from \cite{CaiLiu21JCOMP} on the domain $\D=[-16,16]^2$ with the harmonic plus optical lattice potential
\[
V(x_1,x_2)=\tfrac12\bigl(x_1^2+x_2^2\bigr)+25\sin^2\bigl(\tfrac{\pi x_1}{2}\bigr)+25\sin^2\bigl(\tfrac{\pi x_2}{2}\bigr).
\]
Unless stated otherwise, the quadratic Zeeman parameter and the magnetization are $q=0.5$ and $M=0.3$, respectively. The interaction parameters $\beta_i$ are specified separately for each model below. The models are discretized using quadratic $\mathbb{P}^2$ finite elements on a~uniform mesh with mesh size $h=\frac18$, corresponding to~$256$ elements in each spatial direction and yielding \mbox{$261\,121$} degrees of freedom per spin component. In all experiments, the remaining components of Algorithm~\ref{alg:riemannian-gradient} and its implementation are specified as follows:

\begin{enumerate} [label=(\roman*)]
\item \emph{Initial guess.}
All schemes start from $\bfu_0=u_0\,\bfz$ with $u_0(\bfx)=\pi^{-1/2}e^{-(x_1^2+x_2^2)/2}$ and a~constant vector $\bfz\in\R^{1\times(2F+1)}$ chosen such that $\bfu_0\in\bbSM$.
\item \emph{Stopping criterion.} The iteration is stopped once the $\bfLtwo$-norm of the residual
\[
\Res(\bfu^n)=\calG_{\bfu^{n}}^{\mathrm{spin}}\bfu^n-\lambda(\bfu^n)\,\calI\bfu^n-\mu(\bfu^n)\,\calI(\bfu^n\bfGamma),
\]
with $\lambda(\bfu^n)$ and $\mu(\bfu^n)$ given by~\eqref{eq:lam_mu}, falls below ${\rm tol}_{\rm RGD}=10^{-9}$, or after $n_{\max}=7000$ iterations. Since $E'(\bfu)=\calG_\bfu^{\mathrm{spin}}\bfu$, the residual is independent of the metric used in the iteration and allows a~fair comparison.  
\item \emph{Linear solvers.} The linear systems with the metric operators, which arise in the computation of the ambient gradient and the metric normal vectors (cf.~Corollary~\ref{cor:riemannian-gradient-representation}), are solved with the conjugate gradient method preconditioned with $\calG^{V,q}$. For spin-$1$, the iteration is stopped once the Euclidean norm of the residual falls below ${\rm tol}_{\rm CG}=10^{-12}$, and for spin-$2$, the tolerance is chosen adaptively as ${\rm tol}_{\rm CG}=10^{-3}\,\|\Res(\bfu^n)\|_{\bfLtwo}$. 

\item \emph{Step-size strategies.}
We employ three adaptive step-size strategies that significantly influence the convergence and efficiency of the RGD schemes: 
\begin{itemize}[topsep=2pt,itemsep=1pt]
\item The \emph{non-monotone Malitsky--Mishchenko} (MM) strategy with
\[
\tau_n^{\rm MM}=\min\Bigl\{\max\Bigl\{\tau_{\min},\,\frac{\|\bfu^n-\bfu^{n-1}\|_{\bfLtwo}}{\|\grad_{\calG_{\bfu^n}}E(\bfu^n)-\grad_{\calG_{\bfu^{n-1}}}E(\bfu^{n-1})\|_{\bfLtwo}}\Bigr\},\,\tau_{\max}\Bigr\},
\]
This strategy is a simplified variant of the adaptive Euclidean step-size rule proposed in~\cite{MalM20}. It requires almost no computational cost and has been shown numerically to be effective for multicomponent Gross-Pitaevskii energy minimization problem \cite{AltHPS26,HerSY25}.  In our experiments, we set $\tau_{\min}=10^{-4}$ and ${\tau_{\max}=10^4}$. Note that $\tau_{\max}$ can also be adaptively adjusted to ensure that the step size remains within a range for which the local retractions are well defined.
\item The \emph{non-monotone Barzilai--Borwein} (BB) strategy \cite{BarB88} with
\[
\tau_n^{\rm BB}\!=\!\min\Bigl\{\max\Bigl\{\tau_{\min},\,\frac{\|\bfu^n-\bfu^{n-1}\|_{\calG_{\bfu^n}}^2}{\bigl(\grad_{\calG_{\bfu^n}}\!E(\bfu^n)\!-\!\grad_{\calG_{\bfu^{n-1}}}\!E(\bfu^{n-1}),\bfu^n\!-\!\bfu^{n-1}\bigr)_{\calG_{\bfu^n}}}\Bigr\},\,\tau_{\max}\Bigr\}.
\]
Computing the metric inner products comes at almost no additional cost. We set $\tau_{\min}=10^{-4}$ and choose $\tau_{\max}=4$ for the $\calG^{V,q}$-metric and $\tau_{\max}=20$ for the other metrics. The smaller bound for the $\calG^{V,q}$-metric is needed for stable convergence, since this state-independent metric provides a~less effective preconditioner than the adaptive metrics.
\item The \emph{optimal step size}, obtained by minimizing $\tau\mapsto E\bigl(R_{\bfu^n}(\tau\bfd^n)\bigr)$ by the golden-section search on $[10^{-4},4]$ for the $\calG^{V,q}$-metric and on $[10^{-4},20]$ for the other metrics. The smaller interval for the $\calG^{V,q}$-metric is again required for stability.
\end{itemize}
The BB and MM step-size strategies do not guarantee energy decay at every iteration, whereas the optimal step size is energy diminishing up to numerical precision.
\end{enumerate}

We compare the four metrics from Section~\ref{subsec:examples-metric-operators}: the state-independent metric $\calG^{V,q}$, the den\-si\-ty-adap\-tive metric $\Gdensity{\bfu}$, the diagonal spin-adaptive metric $\calG_\bfu^{\mathrm{dspin}}$, and the full spin-adaptive metric~$\calG_\bfu^{\mathrm{spin}}$. Note that since $q = 0.5>0$ the operators are coercive and hence do not require an additional shift, cf. Section~\ref{subsec:examples-metric-operators}. We also compare three retractions: the $\bfLtwo$-normal retraction introduced in Section~\ref{sec:retraction}, the closed-form retraction from \cite[Section~6.3]{TiCaWuWe20}, and the inexact projection from \mbox{\cite[(3.20)]{CaiLiu21JCOMP}}. All three are local retractions, but they differ in computational cost and in their impact on the convergence of the RGD method. The reference values of the ground state energy $E_{\rm ref}$ and the corresponding Lagrange multipliers $\lambda_{\rm ref}$ and $\mu_{\rm ref}$ are computed using the RGD method based on the $\calG^{V,q}$-metric with a stopping tolerance of $10^{-12}$ combined with the $\bfLtwo$-normal retraction and the MM step-size strategy.


\subsection{\texorpdfstring{Spin-$1$ models}{Spin-1 models}}
For spin-$1$, we consider an~antiferromagnetic ($\beta_1 >0$) and a~ferromagnetic ($\beta_1<0$) model. The antiferromagnetic model is used for a~detailed comparison of the step-size strategies and the retractions for all four metrics. For the ferromagnetic model, we fix the $\bfLtwo$-normal retraction and the MM step size and compare the metrics only. Finally, we study the influence of the magnetization on the ground states of both models. In all runs, the computed energies agree with the reference energy up to~$10^{-11}$, while the Lagrange multipliers match the reference values up to~$10^{-6}$.
The model parameters are chosen as follows:
\begin{itemize}[leftmargin=1.6em]
	\item S1-AF: spin-$1$ antiferromagnetic condensate with interaction parameters $\beta_0\!=\!240.8$, \mbox{$\beta_1=7.5$}.
	\item S1-FM: spin-$1$ ferromagnetic condensate with interaction parameters $\beta_0=885.4$, $\beta_1=-4.1$.
\end{itemize}

\subsubsection{\texorpdfstring{S1-AF model: spin-$1$ antiferromagnetic regime}{S1-AF model: spin-1 antiferromagnetic regime}}

For the S1-AF model, the ground state energy and the corresponding Lagrange multipliers are given by 
\[
	E^\text{S1-AF}_{\rm ref} = 22.415931, \qquad
	  \lambda^\text{S1-AF}_{\rm ref} = 54.195760 
      \qquad 
    \mu^\text{S1-AF}_{\rm ref}= 1.325000. 
\]

\begin{figure}[t]
\centering
\includegraphics[width=1.\textwidth]{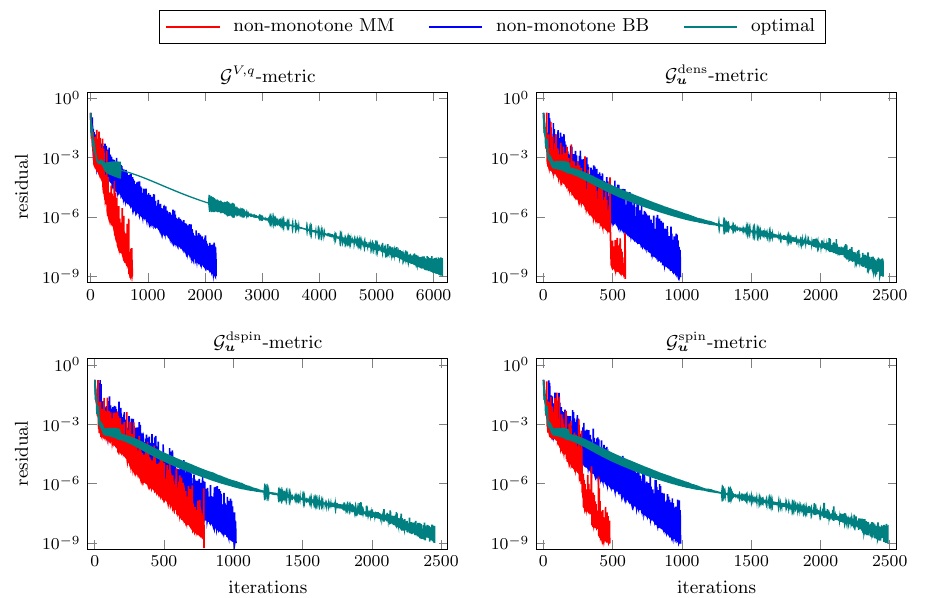}
 	\caption{S1-AF model: $\bfLtwo$-residuals for the four metrics combined with the three step-size strategies, using the $\bfLtwo$-normal retraction.}
 	\label{fig:antiferromagnetic-experiment}
 \end{figure}

\paragraph{Step-size strategies.}
We first compare the performance of the $\bfLtwo$-normal retraction combined with the four metrics and the three step-size strategies defined above. The resulting iteration counts are reported in Table~\ref{tab:S1-AF-stepsize}, and the corresponding $\bfLtwo$-residuals are plotted in Figure~\ref{fig:antiferromagnetic-experiment}. 

\begin{table}[htbp]
    \centering
    \begin{tabular}{lrrr}
    \toprule
    Metric & MM & BB & optimal \\
        \midrule
        $\calG^{V,q}$                & 729 & 2197 & 6154 \\
        $\Gdensity{\bfu}$            & 592 &  991 & 2453 \\
        $\calG_\bfu^{\mathrm{dspin}}$ & 790 & 1021 & 2455 \\
        $\calG_\bfu^{\mathrm{spin}}$ & \textbf{480}  & 992 & 2488 \\
        \bottomrule
    \end{tabular}
    \caption{S1-AF model: iteration counts for the four metrics combined with the three step-size strategies, using the $\bfLtwo$-normal retraction.}
    \label{tab:S1-AF-stepsize}
\end{table}

For all metrics, both non-monotone step-size strategies require far fewer iterations than the optimal step size. The iteration count for BB is almost a third of the iteration count for the optimal step size, while MM, in the most extreme case, even reduces it by a factor of almost nine. Overall, the MM strategy performs best across all metrics. However, unlike the optimal step size, both BB and MM do not guarantee energy decay at every iteration, as required for the convergence result in Theorem~\ref{theo:limit-Riemannian-gradient}.

In terms of iteration counts, the adaptive metrics perform better in almost all cases. Remarkably, the spin-coupled metric $\calG_\bfu^{\mathrm{spin}}$, which retains the full frozen spin interaction, does not always reduce the iteration count significantly compared to the simpler adaptive metrics. Note, however, that fewer iterations do not necessarily lead to shorter computational time, since the metrics differ in their cost per iteration. In particular, the repeated assembly of the state-dependent metric operators can be computationally expensive.

\begin{figure}[t]
\centering
\includegraphics[width=1.\textwidth]{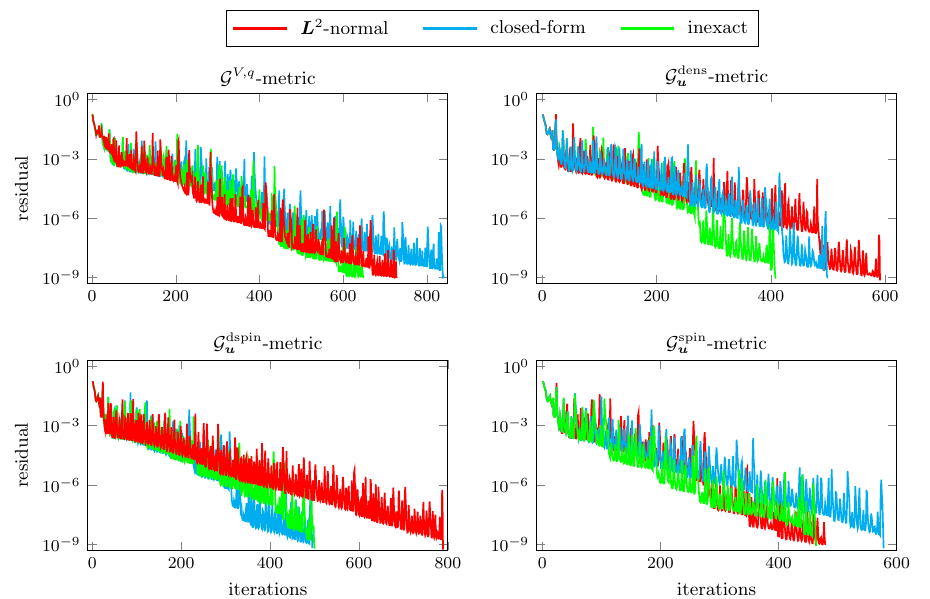}	
	\caption{S1-AF model: $\bfLtwo$-residuals for the four metrics combined with the three retractions, using the MM step-size strategy.}
	\label{fig:S1-AF-retraction}
\end{figure}

\paragraph{Retraction comparison.}
Since the MM step-size strategy consistently requires the least number of iterations, we choose MM and compare the three retractions: $\bfL^2$-normal retraction, closed-form retraction, and inexact projection. The results are reported in Table~\ref{tab:S1-AF-retraction} and Figure~\ref{fig:S1-AF-retraction}.

\begin{table}[htbp]
\centering
\begin{tabular}{lrrr}
\toprule
Metric & $\bfLtwo$-normal & closed-form & inexact \\
\midrule
$\calG^{V,q}$                & 729 & 842 & 649 \\
$\Gdensity{\bfu}$            & 592 & 500 & \textbf{409} \\
$\calG_\bfu^{\mathrm{dspin}}$ & 790 & 496 & 501 \\
$\calG_\bfu^{\mathrm{spin}}$  & 480 & 579 & 465 \\
\bottomrule
\end{tabular}
\caption{S1-AF model: Iteration counts for the four metrics combined with the three retractions, using the MM step-size strategy.}
\label{tab:S1-AF-retraction}
\end{table}

None of the retractions is uniformly superior.
Since each of them requires at most the solution of a~small nonlinear system, their costs per iteration are comparable and negligible compared with the linear solves.  The $\bfLtwo$-normal and closed-form retractions both enforce the mass and magnetization constraints, the former through a Newton iteration and the latter via an explicit formula.
The inexact projection, in contrast, satisfies the constraints only approximately, with an~error that vanishes asymptotically as the iteration converges.

\subsubsection{\texorpdfstring{S1-FM model: spin-$1$ ferromagnetic regime}{S1-FM model: spin-1 ferromagnetic regime}}

\begin{figure}[tbp]
\centering
\includegraphics[width=.9\textwidth]{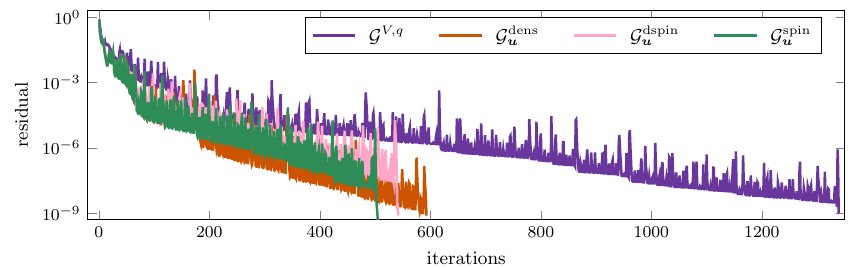}	
	\caption{S1-FM model: $\bfLtwo$-residuals for the four metrics, each combined with the $\bfLtwo$-normal retraction and the MM step-size strategy.}
	\label{fig:S1-FM-metrics}
\end{figure}

For the S1-FM model, the ground state energy and the corresponding Lagrange multipliers are given by
\[
		E^\text{S1-FM}_{\rm ref} = 30.249503, \qquad
		\lambda^\text{S1-FM}_{\rm ref} = 75.182191, 
        \qquad 
        \mu^\text{S1-FM}_{\rm ref} = 0.903682. 
\]
We compare the convergence behavior of the four metrics, each combined with the $\bfLtwo$-normal retraction and the MM step-size strategy. Table~\ref{tab:S1-FM-metrics} reports the iteration counts, and Figure~\ref{fig:S1-FM-metrics} shows the corresponding residual histories.

\begin{table}[htbp]
\centering
\begin{tabular}{lcccc}
\toprule
Metric & $\calG^{V,q}$ & $\Gdensity{\bfu}$ & $\calG_\bfu^{\mathrm{dspin}}$ & $\calG_\bfu^{\mathrm{spin}}$ \\
\midrule
iterations & 1341 & 543 & \textbf{506} & 594 \\
\bottomrule
\end{tabular}
\caption{S1-FM model: iteration counts for the four metrics, each combined with the $\bfLtwo$-normal retraction and the MM step-size strategy.}
\label{tab:S1-FM-metrics}
\end{table}

In general, the results support our observations for the S1-AF model: the state-dependent metrics perform similarly, with the diagonal spin-adaptive metric requiring the least number of iterations. Although the fixed metric $\calG^{V,q}$ may require considerably more iterations than the energy-aware metrics, it offers a~lower computational cost per iteration. Taken together, the results for both spin-$1$ models highlight the benefit of using state-dependent metrics and show that incorporating the full spin interaction into the metric does not necessarily improve overall performance.

\subsubsection{Different magnetizations}
\begin{figure}[t]
		\centering
		\includegraphics[width=\textwidth]{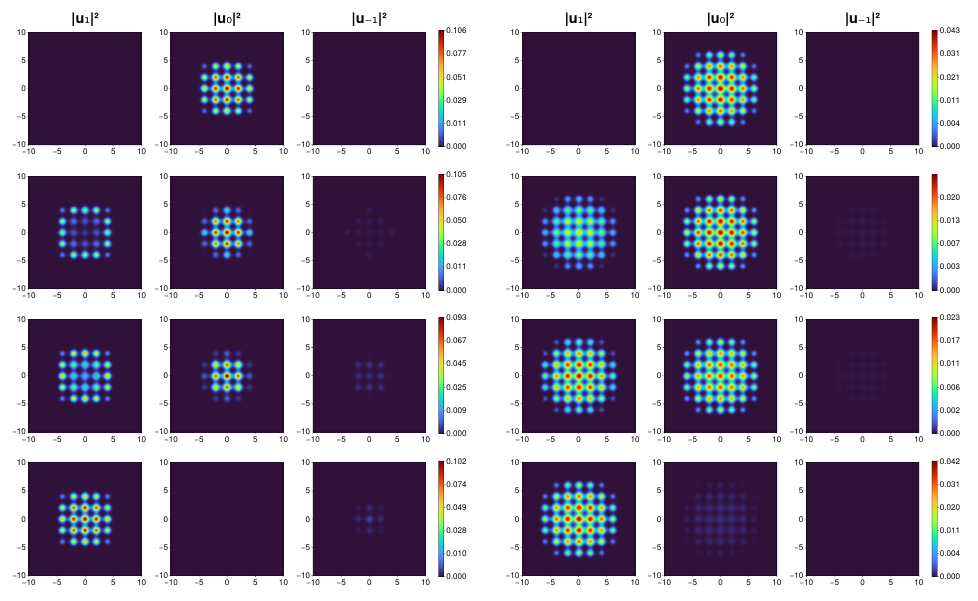}	
		\caption{Spin-$1$ models: ground state component densities for the S1-AF model (left three columns) and the S1-FM model (right three columns), both with $q=0.5$. The rows correspond to magnetizations $M=0.0$, $M=0.3$, $M=0.5$, and $M=0.99$ (from top to bottom). Densities are depicted on the restricted domain $[-10,10]^2$ to highlight their spatial structures.}
		\label{fig:spin1_magnetization}
\end{figure}

We now compute the ground states of the S1-AF and S1-FM models for $M\in\{0,0.3,0.5,0.99\}$  using the RGD method with the $\calG^{V,q}$-metric, the MM step-size strategy, and the \mbox{$\bfLtwo$-nor}\-mal retraction. Table~\ref{tab:spin1_magnetization} reports the resulting ground state energies $E_{\rm g}$, the corresponding Lagrange multipliers $\lambda_{\rm g}$ and $\mu_{\rm g}$, and the squared component norms $N_j=\|u_j\|^2_{L^2}$ for $j=-1, 0,1$, providing a~numerical verification of Theorem~\ref{thrm:exist-nonext-pure-states}. The corresponding densities are shown in Figure~\ref{fig:spin1_magnetization}. 
 
\begin{table}[htbp]
    \centering
    \begin{tabular}{c|c|c c c c c c}
    \hline
    Model & $M$ & $E_{\rm g}$ & $\lambda_{\rm g}$ & $\mu_{\rm g}$
    & $N_1$ & $N_0$ & $N_{-1}$ \\
    \hline
    S1-AF & $0$ & 22.214606 & 54.133830 & 
    --
     & 0.0000 & 1.0000 & 0.0000 \\
     & $0.3$  & 22.415931 & 54.195760 &  1.325000
     & 0.3022 & 0.6955 & 0.0022 \\
     & $0.5$  & 22.551538 & 54.188819 &  1.371751
     & 0.5063 & 0.4875 & 0.0063 \\
     & $0.99$ & 22.860722 & 54.840638&  0.700427
     & 0.9950 & 0.0000 & 0.0050 \\
    \hline
    S1-FM & $0$ & 30.118363 & 75.204561 & --
     & 0.0000 & 1.0000 & 0.0000 \\
     & $0.3$  & 30.249503 & 75.182191 &  0.903682
     & 0.3008 & 0.6983 & 0.0008 \\
     & $0.5$  & 30.341491 & 75.164503 &  0.935218
     & 0.5006 & 0.4988 & 0.0006 \\
     & $0.99$ & 30.578657 & 75.112963 &  0.998793
     & 0.9900 & 0.0100 & 0.0000 \\
    \hline
\end{tabular}
    \caption{Spin-$1$ models: ground state energies, Lagrange multipliers, and squared component $L^2$-norms for different values of $M$ and fixed $q=0.5$. For $M=0$, the values of $\mu_{\rm g}$ are omitted, as they are not uniquely defined for the pure ground states.}
    \label{tab:spin1_magnetization}
\end{table}

For $M=0$, the computed ground states of both models are pure, with the entire mass concentrated in the component $u_0$. Such states are admissible since $M=0$ is an~interior integer magnetization (Theorem~\ref{thrm:exist-nonext-pure-states}(iii)). At such a~state, $\bfu\bfGamma=\bfzero$, and hence $\|\bfu\bfGamma\|_{\bfLtwo}^2-M^2=0$. As a consequence, the Gram matrix~\eqref{eq:Gram} is singular. While the Lagrange multiplier $\lambda_{\rm g}$ is still uniquely determined by \eqref{eq:nlevp}, $\mu_{\rm g}$ is not, since the term $\mu_{\rm g}\,\bfu\bfGamma$ vanishes for every value of~$\mu_{\rm g}$. In particular, the computed values of $\mu_{\rm g}$ are artificial and have no physical meaning in either model. Moreover, the admissible set $\,\bbSM$ is not smooth at pure states (Proposition~\ref{prop:nonsmooth-pure}), so the iterates approach a~singular part of $\,\bbSM$, on which the RGD method is not defined. Nevertheless, the method converges in both cases. 

Increasing the magnetization to $M=0.99$ drives the ground states of both models towards the pure state with mass concentrated in $u_1$. For $M=1$, the admissible set consists of pure states only (Theorem~\ref{thrm:exist-nonext-pure-states}(ii)), so that $\bbSM_{\regs}$ is empty, and the RGD method, which relies on the regularity of the mass and magnetization constraints, is not applicable. Note, however, that in this case, $\bbSM$ is still a~smooth manifold  (Remark~\ref{remark:purestates-MF}), and the problem reduces to the scalar Gross--Pitaevskii problem for~$u_1$, which can be solved with standard methods.

Figure~\ref{fig:spin1_magnetization} illustrates how non-zero magnetization redistributes the mass among the spin components. As the magnetization approaches its extremal value $M=1$, almost the entire mass becomes concentrated in the single component~$u_1$. Moreover, the density plots show that increasing magnetization changes not only the distribution of mass among the components but also their spatial structure, with the square-lattice pattern of the optical potential always being most pronounced in the component that carries most of the mass. 


\subsection{\texorpdfstring{Spin-$2$ models}{Spin-2 models}}

In the spin-$2$ experiments, we consider the following model parameters: 
\begin{itemize}
\item S2-AF model: spin-$2$ antiferromagnetic condensate with interaction parameters \\
    $\beta_0=243.0$, $\beta_1 = 12.1$, and  $\beta_2 = -13.0.$
\item S2-FM model: spin-$2$ ferromagnetic condensate with interaction parameters \\
    $\beta_0=130.6$, $\beta_1 = -25.4$, and $\beta_2 = -125.3.$
\item S2-CY model: spin-$2$ cyclic condensate with interaction parameters \\
    $\beta_0=183.9$, $\beta_1 = 26.8$, and $\beta_2 = 134.7.$
\end{itemize}
The reference energies and the corresponding Lagrange multipliers are given by
\begin{alignat*}{3}
        E^\text{S2-AF}_{\rm ref} &= 22.448849,  \qquad
        \lambda^\text{S2-AF}_{\rm ref} &=54.316013, \qquad 
        \mu^\text{S2-AF}_{\rm ref}&= 1.383106, \\
        E^\text{S2-FM}_{\rm ref} &=15.590663, \qquad
        \lambda^\text{S2-FM}_{\rm ref} &=35.324289, \qquad 
        \mu^\text{S2-FM}_{\rm ref} &=0.467305, \\
        E^\text{S2-CY}_{\rm ref} &= 21.672976, \qquad 
        \lambda^\text{S2-CY}_{\rm ref} &= 52.137460, \qquad 
        \mu^\text{S2-CY}_{\rm ref} &= 0.958195.
\end{alignat*}

\begin{figure}[thb]
    \centering
   \includegraphics[width=0.9\textwidth]{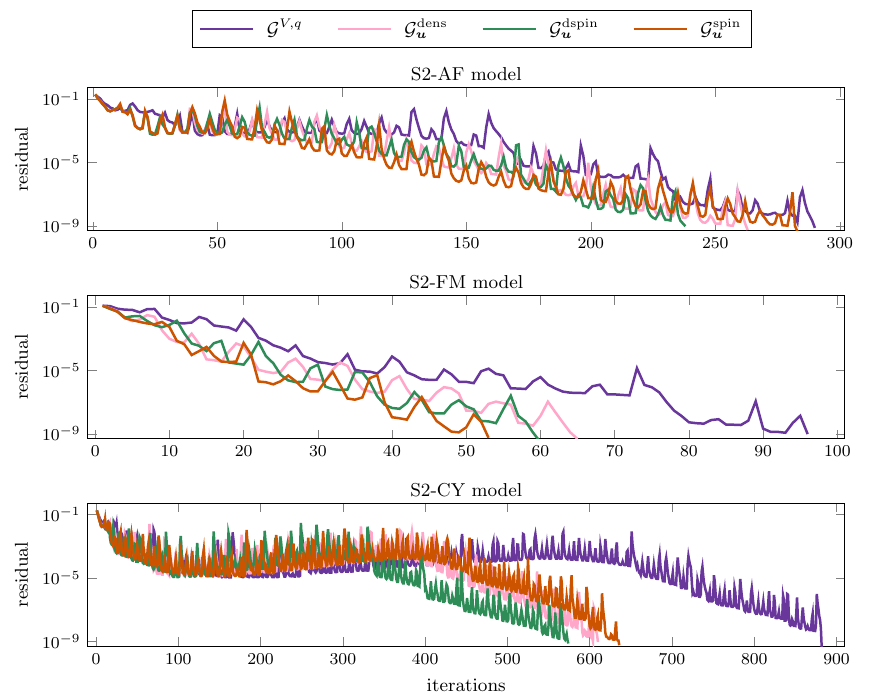}
    \caption{Spin-$2$ models: $\bfLtwo$-residuals for the four metrics, each combined with the $\boldsymbol{L}^2$-normal retraction and the MM step-size strategy.}
    \label{fig:spin2_residuals}
\end{figure}

We start by investigating how the choice of the metric affects the iteration count when using the $\bfLtwo$-normal retraction and the MM step-size strategy. 
In all runs, the computed energies agree with the reference energy up to $10^{-11}$, while the Lagrange multipliers match the reference values up to~$10^{-6}$.
Table~\ref{tab:S2-metric} reports iteration counts, and Figure~\ref{fig:spin2_residuals} presents the residual plots.

\begin{table}[thbp]
    \centering
    \begin{tabular}{lccc}
    \toprule
    Metric & S2-AF & S2-FM & S2-CY \\
        \midrule
        $\calG^{V,q}$                & 290 & 96& 882 \\
        $\Gdensity{\bfu}$            &  264 & 66 & 611 \\
        $\calG_\bfu^{\mathrm{dspin}}$ & 239 & 61 & 575 \\
        $\calG_\bfu^{\mathrm{spin}}$  & 284 & 54 & 637 \\
        \bottomrule
    \end{tabular}
    \caption{Spin-$2$ models: iteration counts for the four metrics, each combined with the $\bfLtwo$-normal retraction and the MM step-size strategy.}
    \label{tab:S2-metric}
\end{table}

\FloatBarrier

\begin{figure}[tb]
		\centering
		 \includegraphics[width=\textwidth]{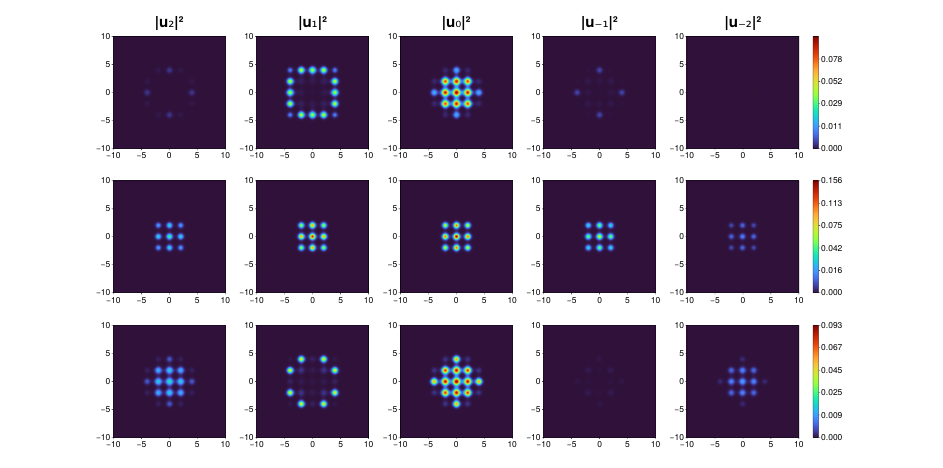}
		\caption{Spin-$2$ models: ground state component densities for the S2-AF, S2-FM, and  S2-CY models (from top to bottom) with $M=0.3$ and $q=0.5$. Densities are depicted on the restricted domain $[-10,10]^2$ to highlight their spatial structures.}
		\label{fig:spin2_densities}
\end{figure}

Figure~\ref{fig:spin2_densities} shows the ground state component densities for the different models, illustrating the strong influence of the interaction parameters on both mass distributions and spatial patterns. 

\FloatBarrier

\begin{figure}[tb]
		\centering
       \includegraphics[width=\textwidth]{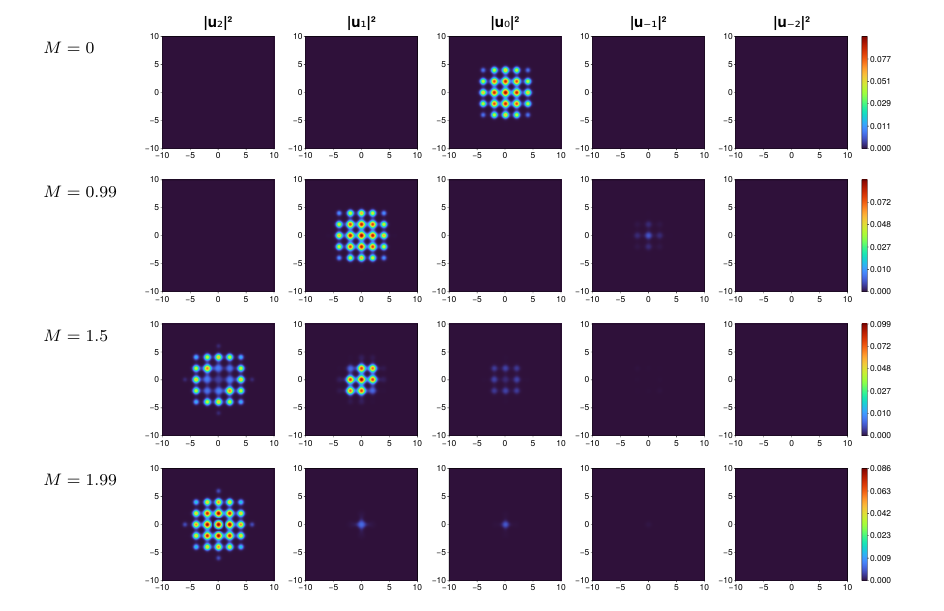}
        \caption{S2-AF model: ground state component densities for different magnetizations~$M$. Densities are shown on the restricted domain $[-10,10]^2$ to highlight their spatial structure.}
		\label{fig:S2-AF-mag}
\end{figure}

\begin{figure}[t]
		\centering
 \includegraphics[width=\textwidth]{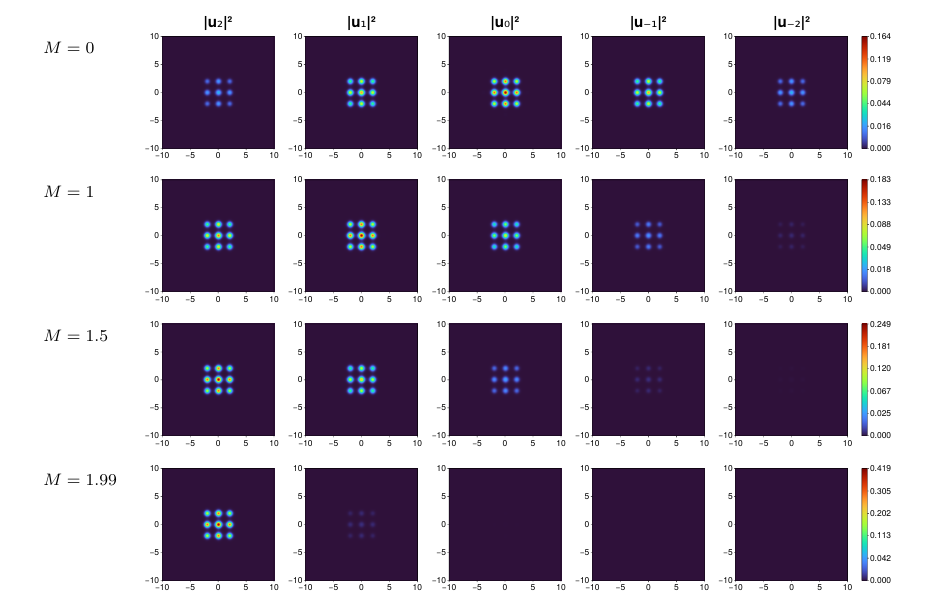}
		\caption{S2-FM model: ground state component densities
        for different magnetizations~$M$. Densities are shown on the restricted domain $[-10,10]^2$ to highlight their spatial structure.}
		\label{fig:S2-FM-mag}
\end{figure}

\begin{figure}[t]
		\centering
    \includegraphics[width=\textwidth]{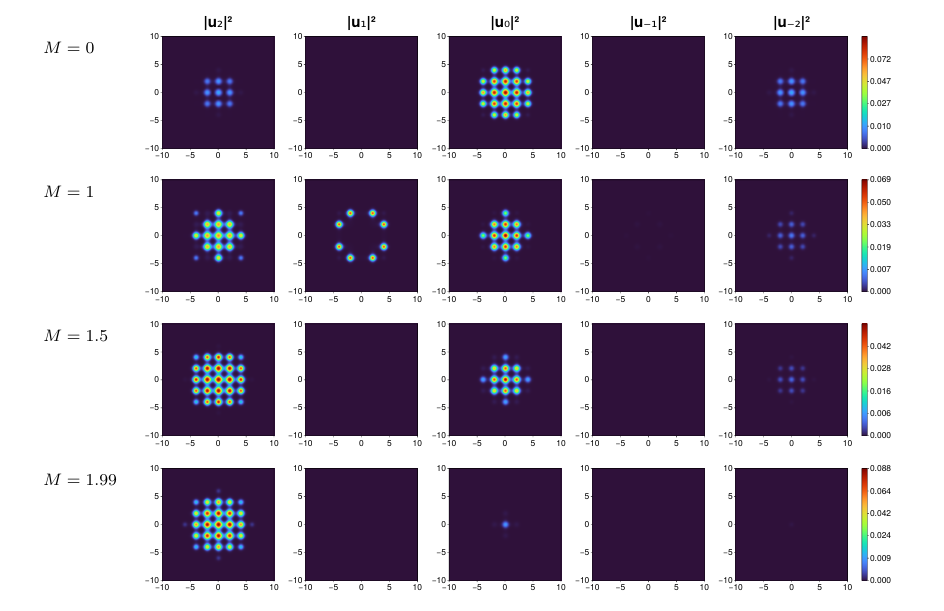}   
		\caption{S2-CY model: ground state component densities for different magnetizations~$M$. Densities are shown on the restricted domain $[-10,10]^2$ to highlight their spatial structure.}
		\label{fig:S2-CY-mag}
\end{figure}

Table~\ref{tab:spin2-magnetization} and Figures~\ref{fig:S2-AF-mag}--\ref{fig:S2-CY-mag} illustrate how the different models respond to changes in magnetization. As $M$ increases, the ground state energies and the magnetic potentials $\mu_{\rm g}$ increase in all models, while the chemical potentials $\lambda_{\rm g}$ decrease in magnitude. Similarly to the spin-$1$ case, as the magnetization tends to its extremal value $M=2$, all components except~$u_2$ become depleted, and the ground state approaches a pure state. 

\begin{table}[h]
    \centering
    \scalebox{.98}{
    \begin{tabular}{@{}c|c|c c c c c c c c@{}}
        \hline
        Model & $M$ & $E_{\rm g}$ & $\lambda_{\rm g}$ & $\mu_{\rm g}$ & $N_{2}$ & $N_{1}$ & $N_0$ & $N_{-1}$& $N_{-2}$ \\
        \hline
        S2-AF & $0$    & 22.206541 & 54.111788 & -- & 0.0000 & 0.0000 & 1.0000 & 0.0000 & 0.0000 \\
                       & $0.99$ & 22.990351 & 54.499174 &1.405042 & 0.0000 & 0.9950 & 0.0000 & 0.0050 & 0.0000 \\
                       & $1.5$  & 24.064471 & 51.542012 & 4.511927 & 0.5107 & 0.4786 & 0.0106 & 0.0000 & 0.0000 \\
                       & $1.99$    & 25.278009 & 50.787651 & 5.184311 & 0.9925 & 0.0051 & 0.0024 & 0.0000 & 0.0000 \\
        \hline
        S2-FM & $0$    & 15.555601 & 35.395904 & $2.03\cdot 10^{-11}$& 0.0487 & 0.2481 & 0.4064 & 0.2481 & 0.0487 \\
                       & $1 $ & 15.943571 & 34.611639 & 1.544729 & 0.2973 & 0.4483 & 0.2137 & 0.0384 & 0.0023 \\
                       & $1.5$  & 16.423433 & 33.668413 & 2.289432 & 0.5774 & 0.3503 & 0.0672 & 0.0049 & 0.0001 \\
                       & $1.99$    & 17.070467 &  32.447049 & 2.986184 & 0.9900 & 0.0099 & 0.0000 & 0.0000 & 0.0000 \\
        \hline
        S2-CY & $0$   & 21.544781 & 52.168772 & $6.41 \cdot 10^{-14}$& 0.0450 & 0.0000 & 0.9100 & 0.0000 & 0.0450 \\
                       & $1$   & 22.557843 & 50.417072 & 3.841483 & 0.4111 & 0.2000 & 0.3776 & 0.0001 & 0.0111 \\
                       & $1.5$ & 23.685085 & 49.707234 & 4.908941 & 0.7554 & 0.0000 & 0.2392 & 0.0000 & 0.0054 \\
                       & $1.99$   & 25.130703 & 45.980533 & 7.372052 & 0.9950 & 0.0000 & 0.0050 & 0.0000 & 0.0000 \\
        \hline
    \end{tabular}}
    \caption{Spin-$2$ models: ground state energies, Lagrange multipliers, and squared component $L^2$-norms for different values of $M$ and fixed $q=0.5$. 
    For the S2-AF model with $M=0$, the value of $\mu_{\rm g}$ is omitted, as it is not uniquely defined for the pure ground state. }
    \label{tab:spin2-magnetization}
\end{table}

For interior integer magnetization, the spin-$2$ models show a~richer variety of ground state structures than the spin-$1$ models. While for $M=0$ the computed ground states of both spin-$1$ models are pure, in the spin-$2$ setting, the RGD iteration converges to a~pure state only for the S2-AF model, and to regular states for the S2-FM and S2-CY models.
A~similar behavior is observed for $M=1$: the computed ground states of the S2-FM and S2-CY models are again regular, whereas the ground state of the S2-AF model appears to be pure. For reasons of numerical stability, we computed it for $M=0.99$ instead, and the resulting ground state is almost pure. This is consistent with the results of Section~\ref{sec:pure-states}, which show that for interior integer magnetization, the admissible set $\,\bbSM$ can contain both pure and regular states, so either type can occur as a~ground state.

The component densities reveal further structural differences between the models. In particular, while the dominant components in the S2-FM model share a~similar grid-like pattern (Figure~\ref{fig:S2-FM-mag}), the S2-AF and S2-CY densities exhibit more varied structures, including asymmetries at intermediate magnetization (Figure~\ref{fig:S2-AF-mag}) and strongly $M$-dependent peak configurations (Figure~\ref{fig:S2-CY-mag}), respectively.  

\section{Conclusion}
\label{sec:conclusion}
In this paper, we have developed a unified Riemannian optimization framework for computing ground states of spinor BECs in an~infinite-dimensional setting. We have established the existence and symmetry properties of ground states, derived their first-order characterization in terms of a~nonlinear eigenvector problem, and analyzed the geometric structure of the admissible set, which, for interior integer magnetizations, contains both regular and pure points. Furthermore, we have introduced a novel retraction based on the $\bfLtwo$-normal displacement of the tangent step and constructed a~general Riemannian gradient descent method that accommodates various Riemannian metrics. Through the choice of the metric, this method offers a~flexible preconditioning strategy that accounts for the structure of the problem and improves convergence. The numerical experiments demonstrate the performance of the proposed framework across a~range of spin systems and interaction regimes. They highlight the influence of the metric on the convergence behavior, the numerical challenges associated with pure states, and the rich variety of ground state structures arising for different model parameters. 

An important direction for future work is a~rigorous local convergence analysis of the proposed optimization method, including the derivation of convergence rates and their dependence on the choice of the Riemannian metric.  

\bigskip\noindent
\textbf{Declaration of generative AI use.} During the preparation of this manuscript, the authors used Claude (Anthropic) for language editing and ChatGPT (OpenAI) to assist with creating TikZ plots and parallelizing the code. After using these tools, the authors reviewed and edited the content as needed and take full responsibility for the content of the final manuscript.


\bibliographystyle{plainurl} 

\def\cprime{$'$}

\appendix

\section{Existence of ground states}
\label{app:existence-spin-F}

We now provide the proof of Theorem~\ref{thm:existence-ground-state}, which establishes the existence of a~ground state $\bfu_\star\in\bbSM$ under Assumptions~\ref{ass:domain}--\ref{ass:stability}.

\begin{proof}[Proof of Theorem~\textup{\ref{thm:existence-ground-state}}]
We first note that $\,\bbSM$ is nonempty. Indeed, let
$\varphi\in H_0^1(\D;\C)$ with $\|\varphi\|_{L^2}=1$. If $M=j_0$ for some
$j_0\in\{-F,\ldots,F\}$, then the state, whose $j_0$-th component is
$\varphi$ and whose remaining components vanish, belongs to $\,\bbSM$.
Otherwise, choose $j_-,j_+\in\{-F,\ldots,F\}$ such that
$j_-<M<j_+$ and set
\[
m_-:=\frac{j_+-M}{j_+-j_-},
\qquad
m_+:=\frac{M-j_-}{j_+-j_-}.
\]
Then $m_-+m_+=1$ and $j_-m_-+j_+m_+=M$, so the state with components
$\sqrt{m_-}\,\varphi$ and $\sqrt{m_+}\,\varphi$ in the $j_-$ and $j_+$
levels, respectively, belongs to $\,\bbSM$.

By Assumptions~\ref{ass:potential} and~\ref{ass:stability}, the trapping
and interaction contributions are nonnegative. Moreover, since
$j^2\leq F^2$ and $\calN(\bfu)=1$, the quadratic Zeeman contribution
satisfies
\[
q\int_{\D}\sum_{j=-F}^F j^2|u_j|^2\,\dx
\geq
\min\{0,qF^2\}.
\]
Consequently, for every $\bfu\in\bbSM$,
\[
E(\bfu)
\,\ge\,
\frac{1}{2}\sum_{j=-F}^F\|\nabla u_j\|_{L^2}^2
+\min\{0,qF^2\} 
\,\ge\, \min\{0,qF^2\},
\]
and hence $E$ is bounded from below on $\,\bbSM$.

Let $(\bfu_n)_{n\in\mathbb{N}}\subset\bbSM$ be a minimizing sequence. The
preceding estimate also shows that $(\bfu_n)_{n\in\mathbb{N}}$ is bounded in
$\bfHonezeroD$. After passing to a subsequence, there exists
$\bfu_\star\in\bfHonezeroD$ such that $
\bfu_n\rightharpoonup\bfu_\star \quad\text{in }\bfHonezeroD.
$
Since $d\leq3$ and $\D$ is bounded by Assumption~\ref{ass:domain}, the compact Sobolev embeddings yield
\[
\bfu_n\to\bfu_\star \quad\text{in }\bfLtwoD \quad\text{and}\quad \text{in } \bfLfourD.
\]
The strong $\bfLtwo$-convergence implies \,\,$\calN(\bfu_\star)=1$ and $\calM(\bfu_\star)=M$,\,\, and therefore $\bfu_\star\in\bbSM$.

The kinetic-energy contribution is weakly lower semicontinuous. The
potential and quadratic Zeeman terms converge by the strong
$\bfLtwo$-convergence and Assumption~\ref{ass:potential}. Finally, the
continuity and quartic growth of $W_{\spin}^{(F)}$ by Assumption~\ref{ass:spin-density}, together with the
strong $\bfLfour$-convergence, imply convergence of the interaction terms. 
Consequently, 
\[
E(\bfu_\star)
\,\leq\,
\liminf_{n\to\infty}E(\bfu_n)
\,=\,
\inf_{\bfu\in\bbSM}E(\bfu) \leq E(\bfu_\star),
\]
so that the infimum is attained at $\bfu_\star \in \bbSM$. Hence, $\bfu_\star$ is a ground state, and the minimum in~\eqref{eq:minE_gs} is well-defined.
\end{proof}

\section{Tangent space at regular points}
\label{app:tang-space-char}

The proof of Proposition~\ref{prop:tang-span-reg-points} characterizing the geometric structure of $\,\bbSM$ is based on the submersion theorem which can be found in \cite[Theorem~3.5.4]{AMR88} and \cite[Theorem~73.C]{Zei-IV}.

\begin{proof}[Proof of Proposition~\textup{\ref{prop:tang-span-reg-points}}]
Let $\calC=(\calN,\calM) : \bfHonezeroD \to \R\times\R$ denote the constraint map. At any regular state $\bfu\in\bbSM$, the derivatives $\calN^{\prime}(\bfu)$ and $\calM^{\prime}(\bfu)$ are linear independent. We now show that this property is equivalent to the surjectivity of $\calC^{\prime}(\bfu)$, thereby allowing us to apply the submersion theorem. 

First, assume that $\calN^{\prime}(\bfu)$ and $\calM^{\prime}(\bfu)$ are linearly independent, but $\calC^{\prime}(\bfu)$ is not surjective. Since the image of $\calC^{\prime}(\bfu)$ is a~linear subspace of the two-dimensional space $\R\times \R$, it must have dimension at most one. 
Let this subspace be spanned by $(q_1,q_2)$. Then, for every $\bfv\in \bfHonezeroD$, 
\[
\langle \calN'(\bfu) , \bfv \rangle = t_{\bfv} q_1 
\qquad
\mbox{and}
\qquad
\langle \calM'(\bfu) , \bfv \rangle = t_{\bfv} q_2
\] 
for some $t_{\bfv}\in\R$. Since $ \calN'(\bfu) $ is not the null mapping, we have $q_1 \not= 0$. Consequently, 
$\langle \calM'(\bfu) , \bfv \rangle = \tfrac{q_2}{q_1} \langle \calN'(\bfu) , \bfv \rangle$,
which contradicts the linear independence of $\calN'(\bfu)$ and $\calM'(\bfu)$. Thus, $\calC^{\prime}(\bfu)$ is surjective. The proof of the other direction is straightforward.

Using the submersion theorem, we finally obtain that the admissible set $\,\bbSM$ is a smooth  submanifold of the Hilbert space $\bfHonezeroD$ (of codimension two) in a neighborhood of $\bfu$ with the 
tangent space $\Tan_{\bfu}\bbSM = \ker \calC^{\prime}(\bfu)= \ker \big( \calN^{\prime}(\bfu), \calM^{\prime}(\bfu) \big)$. 
\end{proof}

\section{Retraction with simultaneous optimal step size calculation}
\label{app:Newton}
We now demonstrate how to carry out the $\bfLtwo$-normal retraction defined in Section~\ref{sec:retraction} and determine the optimal step size that yields the maximal energy reduction in a~single step of the RGD method. For the current iterate $\bfu\in\bbSM$ with $\reg(\bfu)>0$ and the corresponding search direction $\bfd=-\grad_{\calG_u} E(\bfu)\in\Tan_\bfu\bbSM$, we aim to compute $a_{\bfu}(\tau\bfd), b_{\bfu}(\tau\bfd) \in \R$ and the step size $\tau \in [\tau_{\min}, \tau_{\max}]$ with $0<\tau_{\min}<\tau_{\max}$ such that the updated iteration 
\[
R_{\bfu}(\tau \bfd)
        = \bfu + \tau \bfd - a_{\bfu}(\tau\bfd) \bfu - 
		b_{\bfu}(\tau\bfd)\bfu\bfGamma
\]
belongs to the admissible set $\bbSM$.
For a fixed value of $\tau$, the pair $\big(a_{\bfu}(\tau\bfd),b_{\bfu}(\tau\bfd)\big)$ is determined as a~root of 
\begin{align*}
\Phi(a,b) & = \big(\Phi_{\calN}(a,b), \Phi_{\calM}(a,b)\big) \\
& := \big(\calN(\bfu + \tau\bfd - a\,\bfu - b\,\bfu\bfGamma) - 1, \;
\calM(\bfu + \tau\bfd - a\,\bfu - b\,\bfu\bfGamma) - M\big) 
\end{align*}
by using Newton's method. 
Writing the components of $\Phi$ as 
\begin{align*}
\Phi_{\calN}(a,b)
& = a^2 + b^2\|\bfu\bfGamma\|_{\bfLtwo}^2+2abM-2a-2bM+\|\tau\bfd\|_{\bfLtwo}^2,\\
\Phi_{\calM}(a,b)
& = a^2M+b^2(\bfu\bfGamma^2,\bfu\bfGamma)_{\bfLtwo}+2ab\|\bfu\bfGamma\|_{\bfLtwo}^2 -2aM\\
& \quad-2b\big(\|\bfu\bfGamma\|_{\bfLtwo}^2+(\bfu\bfGamma,\tau\bfd\bfGamma)_{\bfLtwo}\big) +(\tau\bfd,\tau\bfd\bfGamma)_{\bfLtwo},
\end{align*}
the Jacobian of $\Phi$ at $(a,b)$ is given by
\[
J_\Phi(a,b) = 2
\begin{bmatrix}
a + bM - 1 & \quad aM + b\|\bfu\bfGamma\|_{\bfLtwo}^2 - M  \\[2pt]
aM + b\|\bfu\bfGamma\|_{\bfLtwo}^2 - M
& \quad 
a\|\bfu\bfGamma\|_{\bfLtwo}^2 
+ b(\bfu\bfGamma^2,\bfu\bfGamma)_{\bfLtwo} 
-\|\bfu\bfGamma\|_{\bfLtwo}^2-(\bfu\bfGamma,\tau\bfd\bfGamma)_{\bfLtwo}
\end{bmatrix}.
\]

Starting from $\big(a_{0},b_{0}) = (0,0)$, the Newton iteration reads
\[
\big(a_{k+1}, b_{k+1}\big)
 =
\big(a_{k}, b_{k}\big)
 - \Phi(a_{k},b_{k})\,J_\Phi(a_{k},b_{k})^{-1}.
\]
At $(a_{0},b_{0})=(0,0)$, the Jacobian has the form 
\[
J_\Phi(0,0) = -2\begin{bmatrix}1 & M\\ M & \|\bfu\bfGamma\|^2_{\bfLtwo}+(\bfu\bfGamma,\tau\bfd\bfGamma)_{\bfLtwo}\end{bmatrix}.
\]
Since $\bfu$ is the regular state, this matrix is invertible by Proposition~\ref{prop:reg_of_u_regular_point} for sufficiently small~$\tau$.
Taking into account that $\big|(\bfu\bfGamma,\tau\bfd\bfGamma)_{\bfLtwo}\big|\leq \tau F^2 \|\bfd\|_{\bfLtwo}$, $J_\Phi(0,0)$ is particularly negative definite provided $\tau<\reg(\bfu)/(F^2\|\bfd\|_{\bfLtwo})$. 

The step size $\tau$ is then chosen by minimizing the energy along the retraction curve, 
\[
\tau_\star = \arg\min_{\tau \in [\tau_{\min}, \tau_{\max}]} E\big(R_{\bfu}(\tau\bfd)\big).
\]
This one-dimensional nonlinear optimization problem can be solved with a~standard method such as golden-section search. 
The Newton iteration for the retraction is nested within this line search, since each evaluation of 
$E\big(R_{\bfu}(\tau\bfd)\big)$ requires one Newton solve. The line search then returns an approximation of the step size that yields the largest energy decrease along the search direction~$\bfd$. 

\end{document}